\documentclass[10pt,reqno]{amsart}

\usepackage[T1]{fontenc}
\usepackage{lmodern}
\usepackage{amsmath,amssymb,amsthm,mathtools}
\usepackage{geometry}
\usepackage{graphicx,adjustbox}
\usepackage{tikz}
\usepackage{cite}
\usepackage{xcolor}
\usetikzlibrary{arrows.meta}
\usepackage[hidelinks]{hyperref}
\hypersetup{pdftitle={A B2 Bailey Lemma and expansions for
		D3(2) CMPP partitions},
  pdfauthor={Xiangyu Ding; Lisa Hui Sun}}
\numberwithin{equation}{section}

\newtheorem{theorem}{Theorem}[section]
\newtheorem{lemma}[theorem]{Lemma}
\newtheorem{proposition}[theorem]{Proposition}

\newtheorem{conjecture}[theorem]{Conjecture}
\theoremstyle{definition}
\newtheorem{definition}[theorem]{Definition}
\theoremstyle{remark}

\newcommand{\Nzero}{\mathbb N_0}
\newcommand{\ch}{\operatorname{ch}}

\begin{document}

\title{A $B_2$ Bailey Lemma and expansions for
 $D_3^{(2)}$  CMPP partitions}

\author{Xiangyu Ding, Lisa Hui Sun}
\email{dingmath@mail.nankai.edu.cn, sunhui@nankai.edu.cn}
\address{Center for Combinatorics, LPMC, Nankai University,
Tianjin 300071, P. R. China}

\begin{abstract}
We prove the four Andrews--Gordon-type identities conjectured by
Kanade, Russell, Tsuchioka and Warnaar in their study of the coloured
partitions introduced by Capparelli, Meurman, A.~Primc and M.~Primc.
We derive an inversion formula for $B_2$ Bailey pairs and use it to
construct a unit pair to start the iteration of
the $B_2$ Bailey lemma. A weighted Bailey pair also gives
a multiple-sum expansion for each product in the $n=2$ case of Primc's
$\mathcal D$ conjecture.
\end{abstract}

\keywords{Bailey lemma, Andrews--Gordon-type identities, coloured partition,   Macdonald identity}
\subjclass[2020]{Primary 05A17; Secondary 11P84, 17B67, 33D15}

\maketitle

\raggedbottom

\section{Introduction and main results}

A partition $\lambda$ of a nonnegative integer $n$ is a finite
nonincreasing sequence of positive integers $(\lambda_1,\ldots,\lambda_\ell)$
with sum $|\lambda|=n$. We call the number of parts equal to $j$ the frequency of $j$ and denote it by $f_j$. Gordon's theorem states that
for $k\ge2$ and $1\le i\le k$, the number of partitions of $n$ satisfying
$f_j+f_{j+1}\le k-1$ for all $j\ge1$ and $f_1\le i-1$
equals the number of partitions of $n$ into parts not congruent to
$0,\pm i$ modulo $2k+1$ \cite{Gordon1961,KRTW}.
When $k=2$, Gordon's theorem reduces to the classical Rogers--Ramanujan identities. Early proofs of these identities are due to Rogers and Ramanujan
\cite{Rogers1894,Rogers1917,RR1919}.

Write $\Nzero=\{0,1,2,\ldots\}$. For $0<|q|<1$ and $m\in\Nzero$, set
\[
 (z;q)_m:=\prod_{j=0}^{m-1}(1-zq^j),\qquad
 (z;q)_\infty:=\prod_{j=0}^{\infty}(1-zq^j).
\]
For finite $m$ and for $m=\infty$, we use the abbreviation $(z_1,\ldots,z_r;q)_m=\prod_{i=1}^r(z_i;q)_m$. Andrews later gave the following multiple-sum expressions for the generating functions in Gordon's theorem \cite{Andrews1974,AndrewsBook}
\begin{equation}\label{eq:Andrews-Gordon}
 \sum_{r_1\ge\cdots\ge r_{k-1}\ge0}
 \frac{q^{r_1^2+\cdots+r_{k-1}^2+r_a+\cdots+r_{k-1}}}
 {\prod_{i=1}^{k-1}(q;q)_{r_i-r_{i+1}}}
 =\frac{(q^a,q^{2k+1-a},q^{2k+1};q^{2k+1})_\infty}
 {(q;q)_\infty},
\end{equation}
where $k\ge2$, $1\le a\le k$, $r_k=0$, and the linear sum is empty
when $a=k$. Bressoud proved the corresponding identities for even moduli
\cite{Bressoud1979,Bressoud1980}. For recent companion identities and
related developments, see Russell \cite{RussellCompanions}.
The multiple sum in \eqref{eq:Andrews-Gordon} can be obtained by iterating Bailey's lemma. This iteration is often called the Bailey method \cite{WarnaarSurvey}. For background on Bailey chains, Bailey lattices and the two-dimensional $A_2$ Bailey lemma, we refer to
\cite{Bailey1949,Slater1952,BaileyLattice,Paule1987,ASW1999,WarnaarSurvey,WarnaarTree}.
Cylindric partitions and specialized affine characters provide
further extensions of \eqref{eq:Andrews-Gordon}
\cite{WarnaarHL2006,BartlettWarnaar,WarnaarCylindric}. Lie-theoretic
and vertex-operator approaches to classical partition identities are
developed, for example, in
\cite{LepowskyMilne1978,Lepowsky1982,LepowskyWilson1981,
LepowskyWilson1982,LepowskyWilson1985,MeurmanPrimc}.

For $0<|p|<1$ and $z\ne0$, Jacobi's triple-product identity gives
the bilateral expansion of $j(z;p)$ \cite[Eq.~(II.28)]{GasperRahman}.
\begin{equation}\label{eq:j-intro}
 j(z;p):=(z,p/z,p;p)_\infty
 =\sum_{r\in\mathbb Z}(-1)^rp^{\binom r2}z^r
 \qquad\text{and }\qquad  \theta(z;p):=(z,p/z;p)_\infty.
\end{equation}

\begin{figure}[htbp]
\centering
\begin{adjustbox}{max width=\linewidth}
\begin{tikzpicture}[x=.84cm,y=.74cm,font=\footnotesize]
  \foreach \i/\inext in {0/-1,0/1,2/1,2/3,4/3,4/5,6/5} {
    \draw[gray!32] (\i,1)--(\inext,2);
    \draw[gray!32] (\inext,2)--(\i,3);
  }
  \draw[line width=1.5pt] (2,1)--(1,2)--(2,3);

  \foreach \i in {2,4,6} {
    \node[fill=white,inner sep=2pt] at (\i,1) {$f_{\i}^{(1)}$};
    \node[fill=white,inner sep=2pt] at (\i,3) {$f_{\i}^{(3)}$};
  }
  \foreach \i in {1,3,5} {
    \node[fill=white,inner sep=2pt] at (\i,2) {$f_{\i}^{(2)}$};
  }
  \node[draw,fill=white,inner sep=2pt] at (0,1) {$k_0$};
  \node[draw,fill=white,inner sep=2pt] at (-1,2) {$k_1$};
  \node[draw,fill=white,inner sep=2pt] at (0,3) {$k_2$};

  \foreach \c in {1,2,3} {
    \node[left] at (-1.65,\c) {$c=\c$};
    \node at (6.65,\c) {$\cdots$};
  }
  \foreach \i in {-1,0,...,6} {
    \node[below] at (\i,.45) {$\i$};
  }
  \node[left] at (-1.65,.45) {$i$};
\end{tikzpicture}
\end{adjustbox}
\caption{The $n=2$ type-$D$ frequency array.}
\label{fig:Dn-array}
\end{figure}
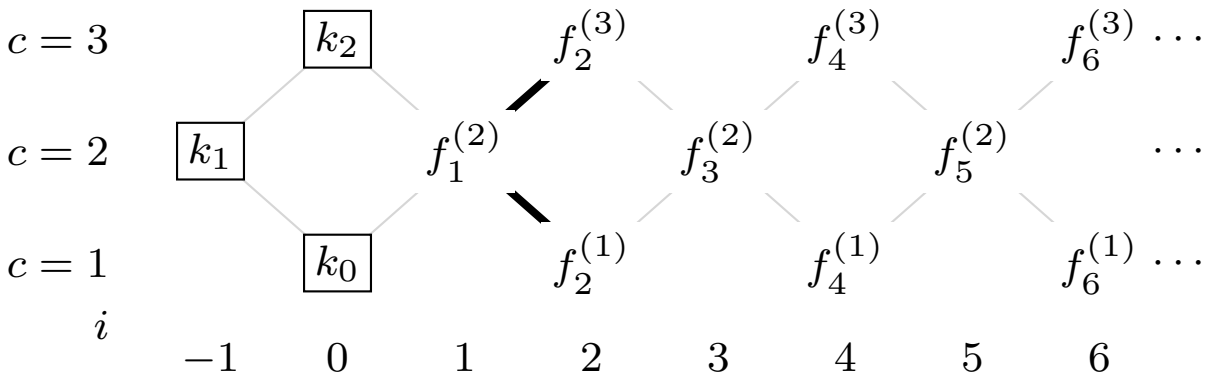

Capparelli, Meurman, A.~Primc and M.~Primc extended Gordon's idea to coloured partitions by imposing bounds along paths in staggered arrays \cite{CMPP,KRTW,MeurmanPrimc,PrimcSikic2016,PrimcSikic2019}. We focus on the frequency arrays for the $\mathcal D$ family. A part $i>0$ of colour
$c$ is allowed only when $i+c$ is odd. Its frequency is denoted by
$f_i^{(c)}$, where $1\le c\le 2n-1$.
Figure~\ref{fig:Dn-array} shows the three frequency rows for $n=2$.

Following \cite[Section~4]{KRTW}, we extend the frequencies to the boundary entries by setting
\[
 f_{-1}^{(2c)}=k_c\quad(1\le c<n),\qquad
 f_0^{(2c-1)}=k_0\delta_{c,1}+k_n\delta_{c,n}\quad(1\le c\le n).
\]
Here $\delta$ is the Kronecker delta. In an array of type $\mathcal D$, a $\mathcal D$-path is a
sequence $P=(f_{i_1}^{(1)},\ldots,f_{i_{2n-1}}^{(2n-1)})$ with $i_c\ge-1$ and
$i_c+c$ odd in every row, and $|i_c-i_{c+1}|=1$ for $1\le c<2n-1$.
We write $\mathcal D_{k_0,\ldots,k_n}$ for the coloured partitions in which
$\sum_{c=1}^{2n-1}f_{i_c}^{(c)}\le k$ along every such path.

Primc conjectured that, for $n\ge2$ and $k>0$, the generating function for $\mathcal D_{k_0,\ldots,k_n}$ has an infinite-product expression with modulus $2k+2n$ \cite[Conjecture~2.1]{Primc}. Kanade, Russell, Tsuchioka and Warnaar later proposed the explicit product formula stated below \cite[Conjecture~4.2]{KRTW}.

\begin{conjecture}[Primc]
\label{conj:Primc-D}
For integers $n\ge2$ and $k\ge1$, and $k_i\in\Nzero$ satisfying
$k_0+\cdots+k_n=k$, set
$\mu_i=k_i+\cdots+k_n$ for $1\le i\le n$. Then
\begin{align*}
 \sum_{\pi\in\mathcal D_{k_0,\ldots,k_n}}q^{|\pi|}
 ={}&\frac{(q^{2k+2n};q^{2k+2n})_\infty^n}
 {(q^2;q^2)_\infty(q;q)_\infty^{n-1}}
 \prod_{1\le i<j\le n}
 \theta(q^{\mu_i-\mu_j-i+j};q^{2k+2n})\\
 &\times\prod_{1\le i<j\le n}
 \theta(q^{\mu_i+\mu_j+2n-i-j+1};q^{2k+2n}).
\end{align*}
\end{conjecture}

When $n=1$, the corresponding formula follows by counting even
parts of multiplicity at most $k=k_0+k_1$. The generating function is
$(q^{2k+2};q^{2k+2})_\infty/(q^2;q^2)_\infty$
\cite[Section~4]{KRTW}.
For $n\ge2$, the case $k=1$ follows from
\cite[Theorem~1.2]{JingMisraSavage}.
Bartholdi proved the case $n=k=2$
\cite[Theorem~B]{Bartholdi2026}.
Yao proved Primc's product formula for arbitrary boundary data
using an interval model and finite transfer matrices
\cite[Section~6]{YaoCMPP2026}.

To study the expansions for the conjecture at $n=2$, put $h=k+2$ and use the quadratic form
\begin{equation}\label{eq:Q-intro}
 \mathcal Q(r,s):=(r+s)^2+s^2.
\end{equation}

 The following four identities were stated after Conjecture~4.9 in \cite{KRTW}.

\begin{conjecture}\label{conj:four-KRTW-identities}
For every integer $k\ge1$, the following identities hold:
\begin{subequations}\label{eq:four-KRTW-identities}
\renewcommand{\theequation}{\theparentequation-\alph{equation}}
\begin{align}
 \sum_{\substack{r_1\ge\cdots\ge r_k\ge0\\
                   0\le s_1\le\cdots\le s_k}}
 \prod_{i=1}^{k}
 \frac{q^{\mathcal Q(r_i,s_i)+s_i}}
 {(q;q)_{r_i-r_{i+1}}(q^2;q^2)_{s_i-s_{i-1}}}
 &=\frac{(q,q^{h-1},q^h;q^h)_\infty}
 {(q;q)_\infty(q;q^2)_\infty},
 \label{eq:product-I}\\
 \sum_{\substack{r_1\ge\cdots\ge r_k\ge0\\
                   0\le s_1\le\cdots\le s_k}}
 \prod_{i=1}^{k}
 \frac{q^{\mathcal Q(r_i,s_i)+r_i+2s_i}}
 {(q;q)_{r_i-r_{i+1}}(q^2;q^2)_{s_i-s_{i-1}}}
 &=\frac{(q,q^{2h-1},q^2,q^{2h-2},q^{2h},q^{2h};q^{2h})_\infty}
 {(q;q)_\infty(q^2;q^2)_\infty},
 \label{eq:product-II}\\
 \sum_{\substack{r_1\ge\cdots\ge r_k\ge0\\
                   0\le s_1\le\cdots\le s_k}}
 \prod_{i=1}^{k}
 \frac{q^{\mathcal Q(r_i,s_i)}}
 {(q;q)_{r_i-r_{i+1}}(q^2;q^2)_{s_i-s_{i-1}}}
 &=\frac{(q^{h-1},q^{h+1},q^h,q^h,q^{2h},q^{2h};q^{2h})_\infty}
 {(q;q)_\infty(q^2;q^2)_\infty},
 \label{eq:product-III}\\
 \sum_{\substack{r_1\ge\cdots\ge r_k\ge0\\
                   0\le s_1\le\cdots\le s_k}}
 \Omega_{\mathbf r}^{\mathbf s}(q)
 \prod_{i=1}^{k}
 \frac{q^{\mathcal Q(r_i,s_i)}}
 {(q;q)_{r_i-r_{i+1}}(q^2;q^2)_{s_i-s_{i-1}}}
 &=\frac{(q^{h-2},q^{h+2},q^{h-1},q^{h+1},q^{2h},q^{2h};q^{2h})_\infty}
 {(q;q)_\infty(q^2;q^2)_\infty}.
 \label{eq:product-IV}
\end{align}
\end{subequations}
Here $r_{k+1}=s_0=0$ and
\begin{equation}\label{eq:Omega-intro-definition}
	\Omega_{\mathbf r}^{\mathbf s}(q)
	:=\sum_{i=1}^{k-1}q^{r_i+2s_i}
	\bigl(1-q^{2(s_{i+1}-s_i)}\bigr)+q^{r_k+2s_k}.
\end{equation}
\end{conjecture}

The evaluations \eqref{eq:product-I} and \eqref{eq:product-II},
together with the product formulas of Griffin, Ono and Warnaar
\cite[Theorems~1.2 and~1.3]{GOW2016},
give the $z=1$ and $z=q$ cases of the Hall--Littlewood identity in
\cite[Conjecture~2.2]{KRTW}.
An earlier version of this paper, uploaded to GitHub on
14 November~2026, contains proofs of all four identities
\cite[Theorem~1.4 and Section~5]{DingSunCMPP2026}.
Sharma subsequently and independently gave alternative proofs of these
identities in the second version of his preprint, dated 27 November~2026
\cite[Theorems~1.1, 1.5 and~1.6]{SharmaKRTW2026}.
His proof of the first identity at every level is fully formalized in
Lean~4 \cite[Section~8]{SharmaKRTW2026}.


\begin{theorem}\label{thm:four-products}
	Conjecture~\ref{conj:four-KRTW-identities} holds for every integer $k\ge1$.
\end{theorem}

The product in Conjecture~\ref{conj:Primc-D} is a specialization of a normalized character of the twisted affine Lie algebra $D_{n+1}^{(2)}$ \cite[Proposition~A.2]{KRTW}. Related character formulas for level-one standard modules of $C_n^{(1)}$ were studied by Dousse and Konan \cite{DousseKonan}. We recall only the notation from affine Lie theory that will be needed below. Further background can be found in \cite{Kac1978,Kac1990,Lepowsky1982}. Let
$\alpha_0,\ldots,\alpha_n$ and $\alpha_0^\vee,\ldots,\alpha_n^\vee$ be the simple
roots and coroots of $D_{n+1}^{(2)}$, and let $\Lambda_0,\ldots,\Lambda_n$ be its fundamental
weights.
Following \cite[Section~2.1]{KRTW}, define
\[
 \boldsymbol\Lambda_0=2\Lambda_0,\qquad
 \boldsymbol\Lambda_i=\Lambda_i\ (1\le i<n),\qquad
 \boldsymbol\Lambda_n=2\Lambda_n.
\]
Thus, if $k_0+\cdots+k_n=k$, the weight $\Lambda=\sum_{i=0}^n k_i\boldsymbol\Lambda_i$ has level $2k$. For the integrable highest-weight module $L(\Lambda)$, we write $\chi_\Lambda=e^{-\Lambda}\ch L(\Lambda)$ for its normalized character. Kanade, Russell, Tsuchioka and Warnaar conjectured that the following specialization
\[
 \varphi_n(e^{-\alpha_0})=\varphi_n(e^{-\alpha_n})=-1,\qquad
 \varphi_n(e^{-\alpha_i})=q\quad (1\le i<n)
\]
gives the generating function for $\mathcal D_{k_0,\ldots,k_n}$
\cite[Conjecture~4.3]{KRTW}:
\[ \varphi_n(\chi_\Lambda) =\sum_{\pi\in\mathcal D_{k_0,\ldots,k_n}}q^{|\pi|}. \]
Yao established this equality as a consequence of the product
formula \cite[Section~6]{YaoCMPP2026} and the character evaluation in
\cite[Proposition~A.2]{KRTW}.

At $n=2$, take $k_0,k_1,k_2\in\Nzero$ with $k_0+k_1+k_2=k$.
With $h=k+2$ as above, set
\begin{equation}\label{eq:parameters-intro}
 \mu_1=k_1+k_2,\qquad \mu_2=k_2,\qquad
 a=k_1+1,\qquad b=k_1+2k_2+2.
\end{equation}
Then $1\le a<b$, $b-a$ is odd, and $a+b\le2h-1$. Using the relation
between $j$ and $\theta$ in \eqref{eq:j-intro}, we can write the product in
Conjecture~\ref{conj:Primc-D} for $n=2$ as
\begin{equation*}
 \frac{j(q^a;q^{2h})j(q^b;q^{2h})}
 {(q;q)_\infty(q^2;q^2)_\infty}.
\end{equation*}

For nonnegative integers $m,n$, we use the rational function introduced in \cite[Eq.~(3.2)]{DingSunPreprint}:
\begin{align}\label{eq:Psi-definition-core}
 \Psi_{m,n}(z,w;q)={}&\frac1{(zq;q)_m(zwq;q)_{2n}}
 \sum_{j=0}^{\min(\lfloor m/2\rfloor,n)}
 \frac{(z^2w)^jq^{2j^2}}
 {(q;q)_{m-2j}(q^2,z^2wq^2;q^2)_j}\notag\\
 &\times\frac{(zwq^{m+1},zwq^{m+2};q^2)_{n-j}}
 {(q^2,wq^2;q^2)_{n-j}}.
\end{align}
 Its iteration property is given in \cite[Theorem~3.3]{DingSunPreprint}.

Given integers $p,t\ge0$, set $\xi=p+2t+1$ and $\eta=p$.
For $a,b$ as in \eqref{eq:parameters-intro}, the corresponding Weyl numerator has the form
\cite{Humphreys,FultonHarris}
\begin{align}\label{eq:Delta-ab-general}
	\Delta_{a,b}(\xi,\eta)={}&1+q^{(b-a)\eta}+q^{(a+b)\xi}
	+q^{(a+b)\xi+(b-a)\eta}\notag\\
	&-q^{a(\xi-\eta)}-q^{a\xi+b\eta}-q^{b\xi-a\eta}
	-q^{b(\xi+\eta)}.
\end{align}
We further define
\begin{equation}\label{eq:g-intro}
 g^{a,b}_{p,t}:=
 q^{\mu_1(1-\xi)-\mu_2\eta}
 \frac{\Delta_{a,b}(\xi,\eta)}{\Delta_{1,2}(\xi,\eta)}.
\end{equation}
Proposition~\ref{prop:weyl-quotient} shows that $g^{a,b}_{p,t}$ is a Laurent polynomial.

For integers $R,U\ge0$, define the terminal factor
\begin{align}\label{eq:tau-terminal-intro}
 \tau^{a,b}_{R,U}(q):={}&
 \sum_{p=0}^{R}\sum_{t=U}^{\infty}
 \Psi_{R-p,t-U}
 \bigl(q^{2p+2t+1},q^{-2p-4t-2};q\bigr)g^{a,b}_{p,t}\notag\\[-1mm]
 &\quad\times
 \frac{q^{(3p^2+p)/2+2pt}H_p(1)}
 {(q^{p+2t+1};q)_p(q^{2t+2};q)_p
  (q^{2p+4t+4};q^2)_\infty},
\end{align}
where
\begin{equation}\label{eq:H-one-intro}
	H_p(1)=\frac{(-1)^p q^{\binom p2}(1+q^p)}{(1+\delta_{p,0})(q^2;q^2)_p}.
\end{equation}
We now give a multiple-sum expansion for the product in Conjecture~\ref{conj:Primc-D} when $n=2$.
\begin{theorem}
\label{thm:intro-general-product}
For 
$k\ge1$,
\begin{align}\label{eq:general-product-direct}
 &\sum_{\substack{r_1\ge\cdots\ge r_k\ge0\\
                   0\le s_1\le\cdots\le s_k}}
 \frac{q^{\sum_{i=1}^{k}
   (\mathcal Q(r_i,s_i)+r_i+2s_i)}
   \tau^{a,b}_{r_k,s_k}(q)}
 {\displaystyle
  \prod_{i=1}^{k-1}(q;q)_{r_i-r_{i+1}}
  \prod_{i=1}^{k}(q^2;q^2)_{s_i-s_{i-1}}}
 =\frac{j(q^a;q^{2h})j(q^b;q^{2h})}
 {(q;q)_\infty(q^2;q^2)_\infty}.
\end{align}
\end{theorem}

The paper is organized as follows. Section~\ref{sec:finite-system} develops the $B_2$ Bailey relation and its inverse. Section~\ref{sec:general-products} then groups the bilateral Macdonald sum into Weyl-group orbits and identifies the resulting numerator quotient with a finite-dimensional character. In Section~\ref{sec:unit-special}, we construct a unit pair. Its iterates give the finite identities used in Section~\ref{sec:product-evaluations} to prove Theorems~\ref{thm:four-products} and~\ref{thm:intro-general-product}.

\section{\texorpdfstring{$B_2$}{B2} Bailey lemma and inversion}
\label{sec:finite-system}

We adopt the convention
\begin{equation*}
 \frac1{(q;q)_m}=\frac1{(q^2;q^2)_m}=0\qquad(m<0).
\end{equation*}

Fix $L\in\Nzero$. For $0\le u\le N$ and $0\le S\le v\le L$, set $Z_{u,v}=xq^{2u+2v}$ and $W_{u,v}=y^{-1}q^{-2u-4v}$, and define
\begin{equation}\label{eq:Bailey-coefficient}
 \mathcal B_{N,S}(u,v;x,y;L)
 :=\Psi_{N-u,v-S}(Z_{u,v},W_{u,v};q).
\end{equation}
We set $\mathcal B_{N,S}(u,v;x,y;L)=0$ outside this range. When the indices are fixed, we abbreviate $Z_{u,v}$ and $W_{u,v}$ to $Z$ and $W$, respectively, and write $d_{u,v}(x,y)=x^uy^vq^{\mathcal Q(u,v)}$.

We use a deformation of the $B_2$ Bailey pair in \cite[Definition~3.1]{DingSunPreprint}.
\begin{definition}[$B_2$ Bailey pair]\label{def:finite-Bailey-pair}
We call two sequences
$\bigl(\alpha_{u,v}\bigr)_{u\ge0,\,0\le v\le L}$ and
$\bigl(\beta_{N,S}\bigr)_{N\ge0,\,0\le S\le L}$
a $B_2$ Bailey pair relative to $(x,y;L)$ if, for every $N\ge0$ and
$0\le S\le L$,
\begin{equation}\label{eq:finite-Bailey-pair}
 \beta_{N,S}
 =\sum_{u=0}^{N}\sum_{v=S}^{L}
 \mathcal B_{N,S}(u,v;x,y;L)\alpha_{u,v}.
\end{equation}
\end{definition}


\begin{lemma}[$B_2$ Bailey lemma]\label{lem:intertwining-core}
For $0\le u\le N$ and $0\le S\le v\le L$, we have
\begin{align}\label{eq:intertwining-entry-core}
 &\sum_{r=u}^{N}\sum_{s=S}^{v}
 \frac{x^ry^sq^{\mathcal Q(r,s)}}
 {(q;q)_{N-r}(q^2;q^2)_{s-S}}
 \Psi_{r-u,v-s}(Z_{u,v},W_{u,v};q)\notag\\
 &\hspace{24mm}=
x^uy^vq^{\mathcal Q(u,v)}\Psi_{N-u,v-S}(Z_{u,v},W_{u,v};q).
\end{align}
Consequently, if $(\alpha,\beta)$ is a $B_2$ Bailey pair relative to $(x,y;L)$, then so is $(\alpha',\beta')$, where
\begin{align}
 \alpha'_{u,v}&=x^uy^vq^{\mathcal Q(u,v)}\alpha_{u,v},
 \label{eq:Bailey-alpha-step}\\
 \beta'_{N,S}&=
 \sum_{r=0}^{N}\sum_{s=S}^{L}
 \frac{x^ry^sq^{\mathcal Q(r,s)}}
 {(q;q)_{N-r}(q^2;q^2)_{s-S}}\beta_{r,s}.
 \label{eq:Kplus-two-sums}
\end{align}
\end{lemma}

\begin{proof}
	By \cite[Theorem~3.3]{DingSunPreprint}, $\Psi_{m,n}$ in \eqref{eq:Psi-definition-core} satisfies
	\begin{equation}\label{eq:Psi-summation-core}
		\sum_{r=0}^{m}\sum_{s=0}^{n}
		\frac{z^rw^sq^{\mathcal Q(r,-s)}}
		{(q;q)_{m-r}(q^2;q^2)_{n-s}}
		\Psi_{r,s}(z,w;q)
		=\Psi_{m,n}(z,w;q).
	\end{equation}
In \eqref{eq:intertwining-entry-core}, put
\[
 R=r-u,\qquad T=v-s.
\]
Expanding $\mathcal Q(u+R,v-T)$ gives
\[
 x^{u+R}y^{v-T}q^{\mathcal Q(u+R,v-T)}
 =x^uy^vq^{\mathcal Q(u,v)}Z^RW^Tq^{\mathcal Q(R,-T)}.
\]
The left-hand side of
\eqref{eq:intertwining-entry-core} becomes
\[
x^uy^vq^{\mathcal Q(u,v)}
 \sum_{R=0}^{N-u}\sum_{T=0}^{v-S}
 \frac{Z^RW^Tq^{\mathcal Q(R,-T)}}
 {(q;q)_{N-u-R}(q^2;q^2)_{v-S-T}}
 \Psi_{R,T}(Z,W;q).
\]
The double sum is the left-hand side of \eqref{eq:Psi-summation-core} with
upper bounds $N-u$ and $v-S$. This proves \eqref{eq:intertwining-entry-core}.
To verify that $(\alpha',\beta')$ is again a $B_2$ Bailey pair, substitute \eqref{eq:finite-Bailey-pair} into \eqref{eq:Kplus-two-sums} and interchange the finite sums. The coefficient of $\alpha_{u,v}$ is then the left-hand side of \eqref{eq:intertwining-entry-core}, whose evaluation gives the required Bailey relation.
\end{proof}

\begin{lemma}[Reciprocity]\label{lem:Psi-reciprocity-core}
For nonnegative integers $m,n$,
\begin{equation}\label{eq:Psi-reciprocity-core}
 \Psi_{m,n}(Z,W;q^{-1})
 =Z^{-m}W^{-n}q^{\mathcal Q(m,-n)+m+2n}
 \Psi_{m,n}(Z^{-1},W^{-1};q).
\end{equation}
\end{lemma}

\begin{proof}
For $0\le j\le\min(\lfloor m/2\rfloor,n)$, put $\ell=n-j$.
The $j$th summand of $\Psi_{m,n}(Z,W;q^{-1})$ in
\eqref{eq:Psi-definition-core} is
\[
 \psi_j(Z,W;q^{-1})=\frac{(Z^2W)^jq^{-2j^2}
 (ZWq^{-m-1},ZWq^{-m-2};q^{-2})_\ell}
 {(Zq^{-1};q^{-1})_m(ZWq^{-1};q^{-1})_{2n}
 (q^{-1};q^{-1})_{m-2j}
 (q^{-2},Z^2Wq^{-2};q^{-2})_j
 (q^{-2},Wq^{-2};q^{-2})_\ell}.
\]
We apply the shifted-factorial inversion formula \cite[Eq.~(1.2.24)]{GasperRahman}
\begin{equation}\label{eq:pochhammer-inversion-core}
	(C;q^{-\delta})_h
	=(-C)^hq^{-\delta\binom h2}(C^{-1};q^\delta)_h
\end{equation}
to write $\psi_j(Z,W;q^{-1})$ as
\[
 \frac{   Z^{-m}W^{-n}q^{m^2-2mn+2n^2+m+2n}   (Z^{-2}W^{-1})^jq^{2j^2}
 (Z^{-1}W^{-1}q^{m+1},Z^{-1}W^{-1}q^{m+2};q^2)_\ell}
 {(Z^{-1}q;q)_m(Z^{-1}W^{-1}q;q)_{2n}
 (q;q)_{m-2j}(q^2,Z^{-2}W^{-1}q^2;q^2)_j
 (q^2,W^{-1}q^2;q^2)_\ell}.
\]
 Summing over $j$ then finishes the proof.
\end{proof}

For $0\le R\le u$ and $v\le T\le L$, define
\begin{align}\label{eq:reciprocal-coefficient}
 \mathcal R_{u,v}(R,T;x,y;L)
 :={}&q^{R-u+2v-2T}
 \Psi_{u-R,T-v}(Z ,W ;q^{-1}),
\end{align}
and set it equal to zero otherwise.

\begin{theorem}[$B_2$ Bailey inversion]\label{thm:inverse-Bailey-summation}
If $(\alpha,\beta)$ satisfies \eqref{eq:finite-Bailey-pair}, then
\begin{equation}\label{eq:inverse-Bailey-sum}
 \alpha_{u,v}
 =\sum_{R=0}^{u}\sum_{T=v}^{L}
 \mathcal R_{u,v}(R,T;x,y;L)\beta_{R,T}.
\end{equation}
For $0\le i\le u$ and $0\le v\le j\le L$, we have   
\begin{equation}\label{eq:scalar-orthogonality}
 \sum_{R=i}^{u}\sum_{T=v}^{j}
 \mathcal R_{u,v}(R,T;x,y;L)
 \mathcal B_{R,T}(i,j;x,y;L)
 =\delta_{u,i}\delta_{v,j}.
\end{equation}
\end{theorem}

\begin{proof}
Throughout this proof, the parameters $x,y,L$ remain fixed, so we omit them. For
$0\le R\le u$ and $v\le T\le L$, we first establish the iterative identity
\begin{align}\label{eq:reciprocal-convolution}
 &\sum_{r=R}^{u}\sum_{s=v}^{T}
 \mathcal R_{u,v}(r,s)
 \frac{x^Ry^Tq^{\mathcal Q(R,T)}}
 {(q;q)_{r-R}(q^2;q^2)_{T-s}}=
x^uy^vq^{\mathcal Q(u,v)}\mathcal R_{u,v}(R,T).
\end{align}

Put
\[
 m=u-R,\qquad n=T-v,\qquad A=u-r,\qquad B=s-v,\qquad d_{u,v}:=x^uy^vq^{\mathcal Q(u,v)}.
\]
Write the left-hand side of
\eqref{eq:reciprocal-convolution} as
\[
 d_{R,T}
 \sum_{A=0}^{m}\sum_{B=0}^{n}
 \frac{q^{-A-2B}\Psi_{A,B}(Z,W;q^{-1})}
 {(q;q)_{m-A}(q^2;q^2)_{n-B}}.
\]
Lemma~\ref{lem:Psi-reciprocity-core} gives
\[
 q^{-A-2B}\Psi_{A,B}(Z,W;q^{-1})
 =Z^{-A}W^{-B}q^{\mathcal Q(A,-B)}
 \Psi_{A,B}(Z^{-1},W^{-1};q).
\]
 Thus, by \eqref{eq:Psi-summation-core},
\begin{align}\label{eq:Psi-1}
	 \sum_{A=0}^{m}\sum_{B=0}^{n}
 \frac{Z^{-A}W^{-B}q^{\mathcal Q(A,-B)}
 \Psi_{A,B}(Z^{-1},W^{-1};q)}
 {(q;q)_{m-A}(q^2;q^2)_{n-B}}
 =\Psi_{m,n}(Z^{-1},W^{-1};q).
\end{align}
Lemma~\ref{lem:Psi-reciprocity-core} with indices $m,n$ also gives
\[
 q^{-m-2n}\Psi_{m,n}(Z,W;q^{-1})
 =Z^{-m}W^{-n}q^{\mathcal Q(m,-n)}
 \Psi_{m,n}(Z^{-1},W^{-1};q).
\]
We use this reciprocity formula on the right-hand side of \eqref{eq:Psi-1} and use the fact
\[
 d_{u,v}Z^{-m}W^{-n}q^{\mathcal Q(m,-n)}=d_{R,T}.
\]
The resulting expression is $d_{u,v}\mathcal R_{u,v}(R,T)$,
which proves \eqref{eq:reciprocal-convolution}.

We next prove \eqref{eq:scalar-orthogonality}.  For $i\le u$ and
$v\le j$, denote its left-hand side by
\[
 \Sigma_{u,v;i,j}:=
 \sum_{R=i}^{u}\sum_{T=v}^{j}
 \mathcal R_{u,v}(R,T)\mathcal B_{R,T}(i,j).
\]
Multiplying $\Sigma_{u,v;i,j}$ by $d_{u,v}$ and applying
\eqref{eq:reciprocal-convolution} to
$d_{u,v}\mathcal R_{u,v}(R,T)$ gives
\begin{align*}
 d_{u,v}\Sigma_{u,v;i,j}
 &={}
 \sum_{R=i}^{u}\sum_{T=v}^{j}
 \sum_{r=R}^{u}\sum_{s=v}^{T}
 \mathcal R_{u,v}(r,s)
 \frac{d_{R,T}}{(q;q)_{r-R}(q^2;q^2)_{T-s}}
 \mathcal B_{R,T}(i,j).
\end{align*}
The indices satisfy
\[
 i\le R\le r\le u,\qquad v\le s\le T\le j.
\]
Since all sums are finite, we may reverse the order to obtain
\begin{align*}
 d_{u,v}\Sigma_{u,v;i,j}
 &={}
 \sum_{r=i}^{u}\sum_{s=v}^{j}\mathcal R_{u,v}(r,s)
 \sum_{R=i}^{r}\sum_{T=s}^{j}
 \frac{d_{R,T}}{(q;q)_{r-R}(q^2;q^2)_{T-s}}
 \mathcal B_{R,T}(i,j)\\
 &=d_{i,j}\Sigma_{u,v;i,j}.
\end{align*}
Here \eqref{eq:intertwining-entry-core}, with
$(N,S,u,v)=(r,s,i,j)$, gives
$d_{i,j}\mathcal B_{r,s}(i,j)$ for the inner sum over $R,T$.
Hence
\[
 (d_{u,v}-d_{i,j})\Sigma_{u,v;i,j}=0.
\]

Now
\[
 \frac{d_{u,v}}{d_{i,j}}
 =x^{u-i}y^{v-j}q^{\mathcal Q(u,v)-\mathcal Q(i,j)}.
\]
Because $x$ and $y$ are independent, $d_{u,v}=d_{i,j}$
as rational functions only when $u=i$ and $v=j$.
Thus $\Sigma_{u,v;i,j}=0$ for $(i,j)\ne(u,v)$.
For $(i,j)=(u,v)$,
\[
 \Sigma_{u,v;u,v}
 =\mathcal R_{u,v}(u,v)\mathcal B_{u,v}(u,v)
 =\Psi_{0,0}(Z,W;q^{-1})\Psi_{0,0}(Z,W;q)=1.
\]
This proves \eqref{eq:scalar-orthogonality}.

Finally, substitute the Bailey relation \eqref{eq:finite-Bailey-pair}
into the right-hand side of \eqref{eq:inverse-Bailey-sum}.  Reordering the
finite sums gives
\begin{align*}
 &\sum_{R=0}^{u}\sum_{T=v}^{L}
 \mathcal R_{u,v}(R,T)\beta_{R,T}=
 \sum_{i=0}^{u}\sum_{j=v}^{L}\alpha_{i,j}
 \sum_{R=i}^{u}\sum_{T=v}^{j}
 \mathcal R_{u,v}(R,T)\mathcal B_{R,T}(i,j).
\end{align*}
By \eqref{eq:scalar-orthogonality}, only the term $i=u,j=v$
survives, giving $\alpha_{u,v}$.
\end{proof}

We next establish two contiguous relations for $\Psi_{m,n}(\rho\sigma,\sigma^{-2};q)$. Here $\rho$ and $\sigma$ are independent parameters.
We set $\Psi_{m,n}(\rho\sigma,\sigma^{-2};q)=0$ if
$m<0$ or $n<0$.

\begin{lemma}
	\label{lem:kernel-contiguous}
	Let $m,n\ge0$, and set
	\[
	r:=\rho q^m,\qquad s:=\sigma q^{m-2n}.
	\]
	Then
	\begin{align}
		&\quad(\rho+\sigma+\rho^{-1}+\sigma^{-1}-2)
		\Psi_{m,n}(\rho\sigma,\sigma^{-2};q) =(r+s+r^{-1}+s^{-1}-2)
		\Psi_{m,n}(\rho\sigma,\sigma^{-2};q)\notag\\
		&\qquad \qquad\qquad\qquad -(r^{-1}+s^{-1})\Psi_{m-1,n}(\rho\sigma,\sigma^{-2};q)
		-s\Psi_{m,n-1}(\rho\sigma,\sigma^{-2};q),
		\label{eq:kernel-contiguous}\\[2pt]
		&\quad(\rho+\rho^{-1})(\sigma+\sigma^{-1})
		\Psi_{m,n}(\rho\sigma,\sigma^{-2};q) =(r+r^{-1})(s+s^{-1})
		\Psi_{m,n}(\rho\sigma,\sigma^{-2};q)\notag\\
		&\qquad\qquad\qquad\qquad-(1+q)\bigl(q^{-1}+(rs)^{-1}\bigr)
		\Psi_{m-1,n}(\rho\sigma,\sigma^{-2};q)\notag\\
		&\qquad\qquad\qquad\qquad+\frac{q}{rs}\Psi_{m-2,n}(\rho\sigma,\sigma^{-2};q)
		-s(r+r^{-1})\Psi_{m,n-1}(\rho\sigma,\sigma^{-2};q).
		\label{eq:kernel-contiguous-second}
	\end{align}
\end{lemma}

\begin{proof}
	For $0\le j\le\min(\lfloor m/2\rfloor,n)$, the $j$th summand of
	$\Psi_{m,n}(\rho\sigma,\sigma^{-2};q)$ is
	\[
	\psi_j(m,n)=
	\frac{\rho^{2j}q^{2j^2}
	\bigl((\rho/\sigma)q^{m+1},(\rho/\sigma)q^{m+2};q^2\bigr)_{n-j}}
	{(\rho\sigma q;q)_m
		\bigl((\rho/\sigma)q;q\bigr)_{2n}
		(q;q)_{m-2j}(q^2,\rho^2q^2;q^2)_j
		(q^2,\sigma^{-2}q^2;q^2)_{n-j}}.
	\]
	Set $\psi_j(m,n)=0$ outside the stated range.

	Define
	\[
	Y_j=\rho^{-1}q^{-2j}(1-q^{2j})(1-\rho^2q^{2j}).
	\]
By direct substitution and simplification, we obtain
	\begin{align*}
		&\bigl(r+s+r^{-1}+s^{-1}
		-\rho-\sigma-\rho^{-1}-\sigma^{-1}\bigr)\psi_j(m,n)\\
		&\qquad-(r^{-1}+s^{-1})\psi_j(m-1,n)-s\psi_j(m,n-1)\\
		&=Y_j\psi_j(m,n)-Y_{j+1}\psi_{j+1}(m,n),\\[2pt]
		&\bigl((r+r^{-1})(s+s^{-1})
		-(\rho+\rho^{-1})(\sigma+\sigma^{-1})\bigr)\psi_j(m,n)\\
		&\qquad-(1+q)\bigl(q^{-1}+(rs)^{-1}\bigr)\psi_j(m-1,n)
		+\frac{q}{rs}\psi_j(m-2,n)-s(r+r^{-1})\psi_j(m,n-1)\\
		&=(\sigma+\sigma^{-1})
			\bigl(Y_j\psi_j(m,n)-Y_{j+1}\psi_{j+1}(m,n)\bigr).
	\end{align*}
	When we sum over $0\le j\le\min(\lfloor m/2\rfloor,n)$, both
	right-hand sides telescope to zero, since $Y_0=0$ and
	$\psi_{\min(\lfloor m/2\rfloor,n)+1}(m,n)=0$. The left-hand sides
	then give \eqref{eq:kernel-contiguous} and
	\eqref{eq:kernel-contiguous-second}, respectively.
\end{proof}

\section{Weyl-group orbits and Weyl numerators}
\label{sec:general-products}

We first record the form of Macdonald's identity and the Weyl--Kac character formula needed for the orbit calculation.
For the parameters in Conjecture~\ref{conj:Primc-D}, put
\[
 H:=k+n,\qquad y_i:=q^{\mu_i+n-i+1/2},
\]
and define the type-$D_n$ Weyl denominator by
\[
 \Delta_{D_n}(y_1,\ldots,y_n)
 :=\prod_{1\le i<j\le n}(1-y_i/y_j)(1-y_iy_j).
\]
Applying the $D_n^{(1)}$ Macdonald identity \cite{Macdonald} as in
\cite[proof of Proposition~A.2]{KRTW} gives
\begin{align}
 \varphi_n(\chi_\Lambda)
 ={}&\frac1{(q^2;q^2)_\infty(q;q)_\infty^{n-1}}
 \sum_{\substack{\boldsymbol r\in\mathbb Z^n\\
 r_1+\cdots+r_n\ \mathrm{even}}}
 \Delta_{D_n}
 \bigl(y_1q^{2Hr_1},\ldots,y_nq^{2Hr_n}\bigr)\notag\\
 &\quad\times
 \prod_{i=1}^n
 q^{2H(2(n-1)\binom{r_i}{2}+(i-1)r_i)}
 y_i^{2(n-1)r_i}.
 \label{eq:higher-rank-Weyl-sum}
\end{align}
For $n=2$, the $D_n^{(1)}$ Macdonald identity factors into two
series \cite[Eq.~(2.7)]{DingSunPreprint}. We evaluate each factor using
Jacobi's triple product identity \eqref{eq:j-intro}.
We group the resulting bilateral expansion into $W(B_2)$-orbits.

In the orthogonal realization of $B_2$, let $e_1=(1,0)$ and
$e_2=(0,1)$. The simple roots are $e_1-e_2$ and $e_2$ \cite{Humphreys}. The positive roots
and fundamental weights are
\[
 \Phi^+(B_2)=\{e_1-e_2,e_2,e_1,e_1+e_2\},\qquad
 \omega_1=e_1,\quad \omega_2=\tfrac12(e_1+e_2).
\]
In particular, $\mu=(\mu_1,\mu_2)=k_1\omega_1+2k_2\omega_2$ is a
dominant integral weight. We use $\omega_i$ for the finite fundamental weights
and $\Lambda_i$ for the affine fundamental weights
\cite{Humphreys,FultonHarris}.
For $z=(z_1,z_2)$ and $\alpha=\alpha'_1e_1+\alpha'_2e_2$, write
$z^\alpha=z_1^{\alpha'_1}z_2^{\alpha'_2}$. The Weyl denominator and its specialization take the following forms
\cite{Humphreys,FultonHarris}.
\begin{equation}\label{eq:Delta-B2-definition}
 \begin{aligned}
 &\Delta_{B_2}(z_1,z_2):=\prod_{\alpha\in\Phi^+(B_2)}(1-z^\alpha)
  =(1-z_1/z_2)(1-z_2)(1-z_1)(1-z_1z_2),\\
 &\Delta_{B_2}(-q^\xi,-q^\eta)
 =(1+q^\xi)(1+q^\eta)(1-q^{\xi-\eta})(1-q^{\xi+\eta}).
 \end{aligned}
\end{equation}
For $(a,b)=(1,2)$, \eqref{eq:Delta-ab-general} equals
$\Delta_{B_2}(-q^\xi,-q^\eta)$.

For $a,b,h$ fixed as in \eqref{eq:parameters-intro},
the Jacobi triple product gives
\begin{align}\label{eq:integer-pair}
	j(q^a;q^{2h})j(q^b;q^{2h})
=\sum_{r,s\in\mathbb Z}(-1)^{r+s}
q^{h(r^2+s^2)+(a-h)r+(b-h)s}.
\end{align}
Introduce the set
\begin{equation*}
 \mathcal L:=\{(\xi,\eta)\in\mathbb Z^2:\xi-\eta\equiv1\pmod2\}
\end{equation*}
and, for $(\xi,\eta)\in\mathcal L$, define
\begin{equation}\label{eq:Ahat-general}
 \widehat A_{a,b;h}(\xi,\eta)
 :=(-1)^\eta
 q^{\frac{h(\xi^2+\eta^2)-(a+b)\xi-(b-a)\eta+a+b-h}{2}}.
\end{equation}
The change of variables
\[
 \xi=1-r-s,\qquad \eta=r-s,
 \qquad
 r=\frac{1-\xi+\eta}{2},\qquad s=\frac{1-\xi-\eta}{2}
\]
maps $\mathbb Z^2$ bijectively onto $\mathcal L$. The signs agree because
$(-1)^{r+s}=(-1)^\eta$, and the exponent in \eqref{eq:integer-pair} becomes the exponent in
\eqref{eq:Ahat-general}. Hence
\begin{equation}\label{eq:lattice-expansion-general}
 j(q^a;q^{2h})j(q^b;q^{2h})
 =\sum_{(\xi,\eta)\in\mathcal L}\widehat A_{a,b;h}(\xi,\eta).
\end{equation}

\begin{figure}[htbp]
	\centering
	\begin{tikzpicture}[scale=.88,>=Stealth,
		every node/.style={font=\small,inner sep=2pt}]
		\fill[gray!12] (0,0)--(0:2.25) arc[start angle=0,end angle=45,radius=2.25]--cycle;
		\foreach \ang in {45,90,135,180,225,270,315}
		{\fill[gray!5] (0,0)--(\ang:2.25)
			arc[start angle=\ang,delta angle=45,radius=2.25]--cycle;}
		\draw[gray!65] (0,0) circle (2.25);
		\draw[->] (-2.65,0)--(2.85,0) node[right] {$\xi$};
		\draw[->] (0,-2.6)--(0,2.85) node[above] {$\eta$};
		\draw[gray!80] (-2.1,-2.1)--(2.1,2.1);
		\draw[gray!80] (-2.1,2.1)--(2.1,-2.1);
		\node at (22.5:1.52) {$\mathcal C$};
		\node[font=\scriptsize] at (67.5:1.55) {$s_1\mathcal C$};
		\node[font=\scriptsize] at (112.5:1.58) {$s_1s_2\mathcal C$};
		\node[font=\scriptsize] at (157.5:1.59) {$s_1s_2s_1\mathcal C$};
		\node[font=\scriptsize] at (202.5:1.6) {$w_0\mathcal C$};
		\node[font=\scriptsize] at (247.5:1.9) {$s_2s_1s_2\mathcal C$};
		\node[font=\scriptsize] at (292.5:1.8) {$s_2s_1\mathcal C$};
		\node[font=\scriptsize] at (337.5:1.56) {$s_2\mathcal C$};
		\node[anchor=south west] at (1.87,1.98) {$\eta=\xi$};
		\node[anchor=south east] at (-1.85,1.98) {$\eta=-\xi$};
		\node[below left] at (0,0) {$0$};
		\node[align=left,anchor=west] at (3.25,1.35)
		{$\mathcal C=\{\xi>\eta>0\}$};
		\node[align=left,anchor=west] at (3.25,.58)
		{$s_1(\xi,\eta)=(\eta,\xi)$};
		\node[align=left,anchor=west] at (3.25,-.19)
		{$s_2(\xi,\eta)=(\xi,-\eta)$};
		\node[align=left,anchor=west] at (3.25,-.96)
		{$w_0=s_1s_2s_1s_2=-1$};
	\end{tikzpicture}
	\caption{The eight Weyl chambers of $B_2$.}
	\label{fig:B2-chambers}
\end{figure}
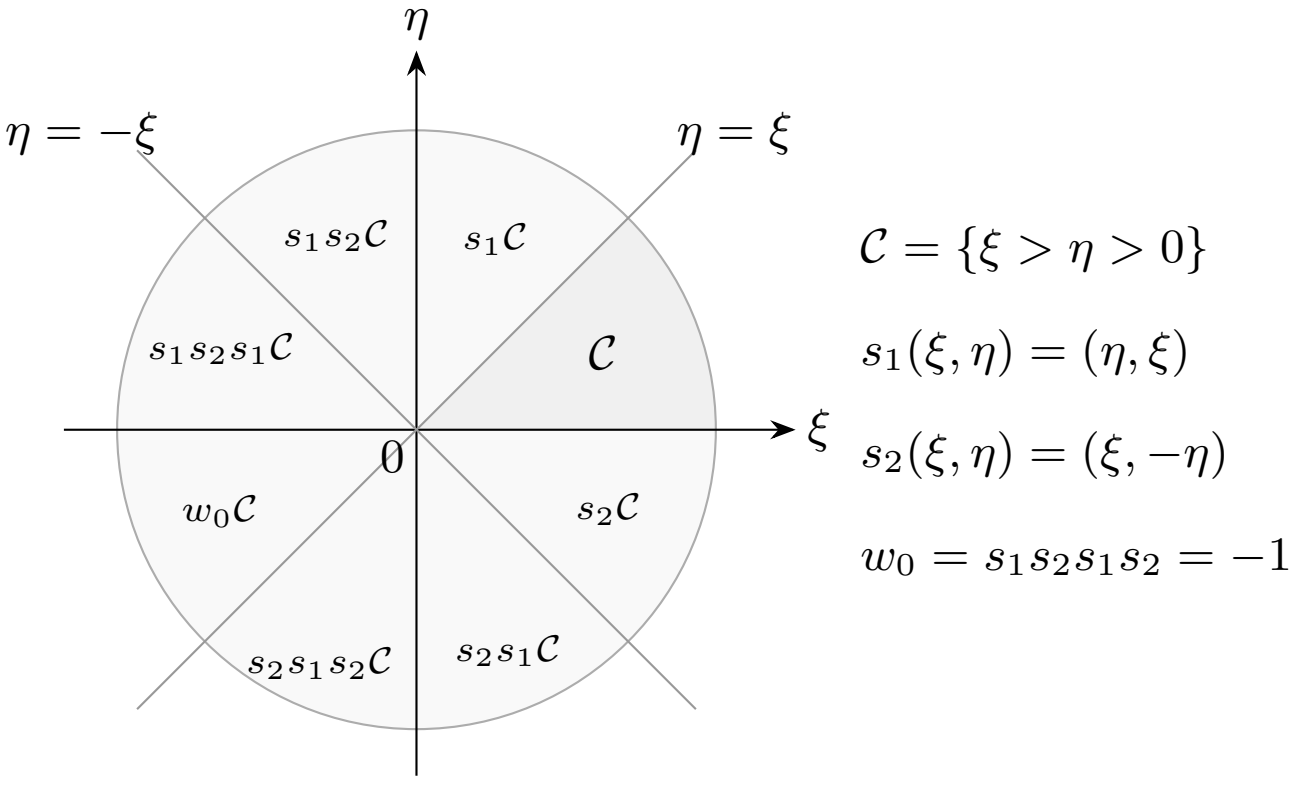

The simple-root inequalities $\xi-\eta>0$ and $\eta>0$ define the
fundamental Weyl chamber $\mathcal C=\{(\xi,\eta)\in\mathbb R^2:\xi>\eta>0\}$.
Its closure is $\overline{\mathcal C}=\{(\xi,\eta):\xi\ge\eta\ge0\}$.
The group $W(B_2)$ acts by independent sign changes and coordinate
interchange \cite[Section~10.1]{Humphreys}. Figure~\ref{fig:B2-chambers} shows the eight images of $\mathcal C$.
The orbit of a point $(\xi,\eta)$ consists of the distinct points among
\[
 (\pm\xi,\pm\eta)\quad\text{and}\quad(\pm\eta,\pm\xi),
\]
with independent signs.

 Define the stabilizer of a point $(\xi,\eta)$ by
\[
\operatorname{Stab}_{W(B_2)}(\xi,\eta)
:=\{\sigma\in W(B_2):\sigma(\xi,\eta)=(\xi,\eta)\}.
\]
For $(\xi,\eta)\in\mathcal L$ and $\varepsilon_1,\varepsilon_2\in\{0,1\}$,
signed permutations preserve the quadratic and constant terms in the exponent of
\eqref{eq:Ahat-general}. Exchanging the coordinates contributes the sign
$(-1)^{\xi-\eta}=-1$, since $(\xi,\eta)\in\mathcal L$. The ratios are therefore
\begin{align*}
	\frac{\widehat A_{a,b;h}((-1)^{\varepsilon_1}\xi,
		(-1)^{\varepsilon_2}\eta)}
	{\widehat A_{a,b;h}(\xi,\eta)}
	&=q^{(a+b)\varepsilon_1\xi+(b-a)\varepsilon_2\eta},\\
	\frac{\widehat A_{a,b;h}((-1)^{\varepsilon_1}\eta,
		(-1)^{\varepsilon_2}\xi)}
	{\widehat A_{a,b;h}(\xi,\eta)}
	&=-q^{a(\xi-\eta)+(a+b)\varepsilon_1\eta+(b-a)\varepsilon_2\xi}.
\end{align*}
Summing over the four sign choices in each formula gives
\begin{align}
	 \sum_{\sigma\in W(B_2)}
	\frac{\widehat A_{a,b;h}(\sigma(\xi,\eta))}
	{\widehat A_{a,b;h}(\xi,\eta)}\notag
	&=(1+q^{(a+b)\xi})(1+q^{(b-a)\eta}) -q^{a(\xi-\eta)}
	(1+q^{(a+b)\eta})(1+q^{(b-a)\xi})\notag\\
	&=\Delta_{a,b}(\xi,\eta),
	\label{eq:orbit-ratio-general}
\end{align}
where the last equality follows by expanding the products and comparing with
\eqref{eq:Delta-ab-general}.

\begin{theorem}[$B_2$ Weyl-chamber decomposition]\label{thm:general-chamber}
For the parameters in \eqref{eq:parameters-intro},
\begin{align}\label{eq:general-chamber}
 j(q^a;q^{2h})j(q^b;q^{2h})
 ={}&\sum_{\substack{\xi>\eta>0\\\xi-\eta\ \mathrm{odd}}}
 \widehat A_{a,b;h}(\xi,\eta)\Delta_{a,b}(\xi,\eta)+\frac12
 \sum_{\substack{\xi>0\\\xi\ \mathrm{odd}}}
 \widehat A_{a,b;h}(\xi,0)\Delta_{a,b}(\xi,0).
\end{align}
\end{theorem}

\begin{proof}
To find the unique orbit representative in $\overline{\mathcal C}$,
take absolute values and put the larger coordinate first. For a point in $\mathcal L$,
the coordinates have opposite parity, so the interior and boundary representative satisfies
\[
 \xi>\eta>0,
 \qquad\text{or}\qquad
 \xi>0,\quad\eta=0,
\]
with $\xi$ necessarily odd in the second case.

All eight signed permutations of a representative in the open chamber
are distinct. For a representative $(\xi,0)$, changing the sign of the
zero coordinate fixes the point, so the orbit has four points.
Multiplying \eqref{eq:orbit-ratio-general} by
$\widehat A_{a,b;h}(\xi,\eta)$ counts each interior orbit point once
and each boundary orbit point twice. Dividing the boundary contribution by two and
summing over the representatives in \eqref{eq:lattice-expansion-general}
gives \eqref{eq:general-chamber}.
\end{proof}


Put
\[
 A:=\frac{a+b}{2}=\mu_1+\frac32,
 \qquad C:=\frac{b-a}{2}=\mu_2+\frac12,\qquad\rho=(3/2,1/2)
\]
and define
\begin{align}\label{eq:alternant-plus}
 \mathcal A^{\mathrm{sym}}_{A,C}(X,Y)
 :={}&(X^A+X^{-A})(Y^C+Y^{-C})-(X^C+X^{-C})(Y^A+Y^{-A}).
\end{align}
For $X=q^\xi$ and $Y=q^\eta$, direct expansion gives
\begin{equation}\label{eq:Delta-alternant-relation}
 \Delta_{a,b}(\xi,\eta)
 =X^AY^C\mathcal A^{\mathrm{sym}}_{A,C}(X,Y).
\end{equation}
We form the quotient
\[
\mathcal P_\mu(X,Y):=
\frac{\mathcal A^{\mathrm{sym}}_{A,C}(X,Y)}
{\mathcal A^{\mathrm{sym}}_{3/2,1/2}(X,Y)}.
\]

For a finite-dimensional $B_2$-module $V$, its formal character is
\cite{Humphreys,FultonHarris}
\[
 (\ch V)(X,Y)=\sum_\nu (\dim V[\nu])X^{\nu_1}Y^{\nu_2},
\]
where $V[\nu]$ is the weight space of weight $\nu=(\nu_1,\nu_2)$
in orthogonal coordinates.

\begin{proposition}[Quotient of Weyl numerators]
\label{prop:weyl-quotient}
If $V_\mu$ is the
irreducible finite-dimensional $B_2$-module of highest weight $\mu$, then
\begin{equation}\label{eq:finite-module-evaluation}
 \mathcal P_\mu(X,Y)
 =(-1)^{\mu_1+\mu_2}(\ch V_\mu)(-X,-Y).
\end{equation}
Whenever $\Delta_{1,2}(\xi,\eta)\ne0$, this gives
\begin{equation}\label{eq:Delta-quotient}
 \frac{\Delta_{a,b}(\xi,\eta)}{\Delta_{1,2}(\xi,\eta)}
 =q^{\mu_1\xi+\mu_2\eta}
 \mathcal P_\mu(q^\xi,q^\eta).
\end{equation}
 For integers $\xi\ge\eta\ge0$, every exponent of $q$ in
$\mathcal P_\mu(q^\xi,q^\eta)$ lies in the interval
\begin{equation}\label{eq:Weyl-exponent-bounds}
 [-\mu_1\xi-\mu_2\eta,\ \mu_1\xi+\mu_2\eta].
\end{equation}
Consequently, with $\xi=p+2t+1$ and $\eta=p$,
\begin{equation}\label{eq:g-degree-bound}
 g^{a,b}_{p,t}
 =q^{\mu_1}\mathcal P_\mu(q^{p+2t+1},q^p)
 \in q^{-(\mu_1+\mu_2)p-2\mu_1t}\mathbb Z[q].
\end{equation}
\end{proposition}

\begin{proof}
In the orthogonal basis $e_1,e_2$ of $\mathbb R^2$, the simple
roots of $B_2$ are $\alpha_1=e_1-e_2$ and $\alpha_2=e_2$. The positive
roots $e_1-e_2,e_2,e_1,e_1+e_2$ have half-sum $\rho$ as given above.
By the highest-weight property \cite[Section~20]{Humphreys}, every weight
$\nu$ of $V_\mu$ has the form
\[
 \nu=\mu-n_1(e_1-e_2)-n_2e_2
  =(\mu_1-n_1)e_1+(\mu_2+n_1-n_2)e_2,
  \qquad n_1,n_2\in\Nzero.
\]
In particular, every weight has integral coordinates. Since
$V_\mu$ has finite dimension, its character belongs to
$\mathbb Z[X^{\pm1},Y^{\pm1}]$.

For half-integers \(E>F>0\), define
	\[
	\mathcal A^{\mathrm{alt}}_{E,F}(X,Y)
	:=
	(X^E-X^{-E})(Y^F-Y^{-F})
	-(X^F-X^{-F})(Y^E-Y^{-E}).
	\]
	Since $(A,C)=\mu+\rho$, the Weyl character formula for $B_2$ \cite[Lecture~24]{FultonHarris} gives
\[
	(\operatorname{ch}V_\mu)(X,Y)
	=
	\frac{\mathcal A^{\mathrm{alt}}_{A,C}(X,Y)}
	{\mathcal A^{\mathrm{alt}}_{3/2,1/2}(X,Y)}.
	\]

	Let
	\[
	(-X)^{1/2}=\mathrm iX^{1/2},
	\qquad
	(-Y)^{1/2}=\mathrm iY^{1/2}.
	\]
	If \(E=e+\tfrac12\) with \(e\in\mathbb Z\), then
	\[
	(-X)^E-(-X)^{-E}
	=\mathrm i(-1)^e(X^E+X^{-E}),
	\]
	and the same formula holds with \(X\) replaced by \(Y\).
	Since
	\[
	A-\frac12=\mu_1+1,\qquad C-\frac12=\mu_2,
	\]
	it follows that
	\[
	\mathcal A^{\mathrm{alt}}_{A,C}(-X,-Y)
	=
	(-1)^{\mu_1+\mu_2}
	\mathcal A^{\mathrm{sym}}_{A,C}(X,Y).
	\]
	Taking \((A,C)=(\tfrac32,\tfrac12)\) gives the corresponding identity for the Weyl denominator
	\[
	\mathcal A^{\mathrm{alt}}_{3/2,1/2}(-X,-Y)
	=
	\mathcal A^{\mathrm{sym}}_{3/2,1/2}(X,Y).
	\]
	Dividing the two evaluations proves
\eqref{eq:finite-module-evaluation}. In particular,
$\mathcal P_\mu(X,Y)\in\mathbb Z[X^{\pm1},Y^{\pm1}]$.
Applying \eqref{eq:Delta-alternant-relation} at $(a,b)$ and $(1,2)$
expresses the quotient in \eqref{eq:Delta-quotient} as
$X^{\mu_1}Y^{\mu_2}\mathcal P_\mu(X,Y)$. Substituting $X=q^\xi$ and $Y=q^\eta$
gives \eqref{eq:Delta-quotient}.

Expanding \eqref{eq:finite-module-evaluation} by weights gives
\[
\mathcal P_\mu(X,Y)
=\sum_\nu (-1)^{\mu_1+\mu_2+\nu_1+\nu_2}
\bigl(\dim V_\mu[\nu]\bigr)X^{\nu_1}Y^{\nu_2}.
\]
Both alternants in the definition of $\mathcal P_\mu$ are
invariant under $(X,Y)\mapsto(X^{-1},Y^{-1})$ by
\eqref{eq:alternant-plus}. Comparing coefficients before and after this substitution shows that
$-\nu$ is a weight whenever $\nu$ is. For a weight
	$\nu=\mu-n_1(e_1-e_2)-n_2e_2$, we have
\[
\mu-(-\nu)
=(2\mu_1-n_1)(e_1-e_2)
+\bigl(2(\mu_1+\mu_2)-n_2\bigr)e_2.
\]
Since $-\nu$ is a weight, both simple-root coefficients are
	nonnegative. Thus the indices of every weight in the expansion satisfy
	$0\le n_1\le 2\mu_1$ and $0\le n_2\le 2(\mu_1+\mu_2)$. For
	$\xi\ge\eta\ge0$, these bounds give
\[
0\le n_1(\xi-\eta)+n_2\eta
\le 2\mu_1(\xi-\eta)+2(\mu_1+\mu_2)\eta
=2(\mu_1\xi+\mu_2\eta).
\]
After substituting $X=q^\xi$ and $Y=q^\eta$, the exponent
	associated with $\nu$ is
\[
\nu_1\xi+\nu_2\eta
=\mu_1\xi+\mu_2\eta-n_1(\xi-\eta)-n_2\eta.
\]
Hence every exponent lies in the interval
	\eqref{eq:Weyl-exponent-bounds}.
Substituting \eqref{eq:Delta-quotient} into \eqref{eq:g-intro}
and using \eqref{eq:Weyl-exponent-bounds} gives \eqref{eq:g-degree-bound}.
\end{proof}

\section{Applications of the unit Bailey pair}
\label{sec:unit-special}

We start with a $B_2$ Bailey pair $(\alpha,\beta)$ and set
$\beta^{(0)}=\beta$. For $j\ge1$, let $\beta^{(j)}$ be the second
sequence after $j$ applications of \eqref{eq:Bailey-alpha-step} and
\eqref{eq:Kplus-two-sums}. With $r_0=N$ and $s_0=S$, we have
\begin{align}
	\beta^{(j)}_{N,S}
	={}&\sum_{\substack{N=r_0\ge r_1\ge\cdots\ge r_j\ge0\\
			S=s_0\le s_1\le\cdots\le s_j\le L}}
	\prod_{i=1}^{j}
	\frac{x^{r_i}y^{s_i}q^{\mathcal Q(r_i,s_i)}}
	{(q;q)_{r_{i-1}-r_i}(q^2;q^2)_{s_i-s_{i-1}}}
	\beta_{r_j,s_j},
	\label{eq:iterated-Bailey-path}\\
	={}&\sum_{u=0}^{N}\sum_{v=S}^{L}
	\mathcal B_{N,S}(u,v;x,y;L)d_{u,v}(x,y)^j\alpha_{u,v}.
	\label{eq:iterated-Bailey-coefficients}
\end{align}
We now construct the unit $B_2$ Bailey pair.

\begin{proposition}
	The unit $B_2$ Bailey pair has entries
	  \begin{align}
	 	&\alpha^{(0)}_{u,v}
	 	=q^{-u-2L+2v}\Psi_{u,L-v}(Z_{u,v},W_{u,v};q^{-1}),\label{eq:initial-alpha-general}\\
	 &	\beta^{(0)}_{N,S}=\delta_{N,0}\delta_{S,L}.\label{eq:reference-beta-general}
	 \end{align}
\end{proposition}

\begin{proof}
	For the unit $B_2$ Bailey pair, we choose $\beta^{(0)}$ with just one nonzero entry, at $(N,S)=(0,L)$. Thus
\begin{align*}
 \beta^{(0)}_{N,S}=\delta_{N,0}\delta_{S,L}.
\end{align*}
Bailey inversion \eqref{eq:inverse-Bailey-sum} then gives the stated expression for $\alpha^{(0)}_{u,v}$.
\end{proof}


Multiplying the first sequence $\alpha^{(0)}_{u,v}$ by the
weight $g^{a,b}_{u,v}$ in \eqref{eq:g-intro} gives a new Bailey pair
whose $\beta$ sequence is
\begin{align*}
 E^{a,b}_{R,U}(L;x,y;q)={}&
 \sum_{u=0}^{R}\sum_{v=U}^{L}
 \Psi_{R-u,v-U}(Z_{u,v},W_{u,v};q)\notag\\
 &\hspace{20mm}\times g^{a,b}_{u,v}
 q^{-u+2v-2L}
 \Psi_{u,L-v}(Z_{u,v},W_{u,v};q^{-1}).
\end{align*}
One more Bailey step \eqref{eq:Kplus-two-sums} gives
\begin{align}
 \widetilde E^{a,b}_{R,U}(L;x,y;q)
 :={}&\sum_{r=0}^{R}\sum_{s=U}^{L}
 \frac{x^ry^sq^{\mathcal Q(r,s)}}
 {(q;q)_{R-r}(q^2;q^2)_{s-U}}
 E^{a,b}_{r,s}(L;x,y;q)
\notag \\
 ={}&\sum_{u=0}^{R}\sum_{v=U}^{L}
 \Psi_{R-u,v-U}(Z_{u,v},W_{u,v};q)
 x^uy^vq^{\mathcal Q(u,v)-u+2v-2L}g^{a,b}_{u,v}\notag\\
 &\hspace{24mm}\times
 \Psi_{u,L-v}(Z_{u,v},W_{u,v};q^{-1}).
 \label{eq:Etilde-explicit}
\end{align}
The sequences $d_{u,v}g^{a,b}_{u,v}\alpha^{(0)}_{u,v}$ and
$\widetilde E^{a,b}_{R,U}(L;x,y;q)$ therefore form a Bailey pair relative
to $(x,y;L)$.

Set $r_0=N$ and $s_0=0$, and define
\begin{align}
 S^{a,b}_{N,L}(x,y):={}&
 \sum_{\substack{N\ge r_1\ge\cdots\ge r_k\ge0\\
                  0\le s_1\le\cdots\le s_k\le L}}
 \prod_{i=1}^{k}
 \frac{x^{r_i}y^{s_i}q^{\mathcal Q(r_i,s_i)}}
 {(q;q)_{r_{i-1}-r_i}(q^2;q^2)_{s_i-s_{i-1}}}\times
 \widetilde E^{a,b}_{r_k,s_k}(L;x,y;q).
 \label{eq:general-finite-path-sum}
\end{align}
Applying $k$ further Bailey steps to $\widetilde E^{a,b}_{R,U}$ gives
$S^{a,b}_{N,L}$ by \eqref{eq:iterated-Bailey-path}.
Since $h-1=k+1$, \eqref{eq:iterated-Bailey-coefficients} yields
\begin{equation}\label{eq:general-finite-expansion}
 S^{a,b}_{N,L}(x,y)
 =\sum_{u=0}^{N}\sum_{v=0}^{L}
 \mathcal B_{N,0}(u,v;x,y;L)
(x^uy^vq^{\mathcal Q(u,v)})^{h-1}g^{a,b}_{u,v}\alpha^{(0)}_{u,v}.
\end{equation}

 Keep $x$ and $y$ independent, set $\Gamma_L=y^Lq^{2L^2}$, and fix $u,v\ge0$. We take the
limits coefficientwise in $q$. Let
\begin{equation*}
 \overline{\mathcal B}_{u,v}(x,y)
 :=\lim_{N\to\infty}(q;q)_\infty
 \mathcal B_{N,0}(u,v;x,y;L),
\end{equation*}
and
\begin{equation*}
 \overline\alpha_{u,v}(x,y)
 :=\lim_{L\to\infty}
 \frac{(q^2;q^2)_\infty}{\Gamma_{L}}\alpha^{(0)}_{u,v}.
\end{equation*}
The value of $\overline{\mathcal B}_{u,v}(x,y)$ is independent
of $L$ for $L\ge v$.

\begin{lemma}\label{lem:pointwise-vacuum}
For each fixed pair $u,v\ge0$,
\begin{align}\label{eq:Bbar-vacuum}
 \overline{\mathcal B}_{u,v}(x,y)
 ={}&
 \frac{((x/y)^2q^{2-2v};q^2)_v}
 {(xq^{2u+2v+1};q)_\infty
  ((x/y)q^{1-2v};q)_{2v}}\notag\\
 &\times
 \frac1{(q^2;q^2)_v
  (y^{-1}q^{-2u-4v+2};q^2)_v
  ((x^2/y)q^{2u+2};q^2)_v},
\end{align}
and
\begin{align}\label{eq:alphabar-vacuum}
 \overline\alpha_{u,v}(x,y)
 ={}&\frac{(-1)^u y^{-v}q^{u(u-1)-2v^2}
  ((x^2/y)q;q^2)_{\lfloor u/2\rfloor}}
 {(q;q)_u
  ((x^2/y)q^{2\lceil u/2\rceil};q^2)_{\lfloor u/2\rfloor}}
 \notag\\[-1mm]
 &\times\frac1{(xq^{u+2v};q)_u
  ((y/x)q^{2v+1};q)_u
  (yq^{2u+4v+2};q^2)_\infty}.
\end{align}
\end{lemma}

\begin{proof}
Substituting \eqref{eq:Psi-definition-core} in the definition of
$\overline{\mathcal B}_{u,v}(x,y)$ and letting $N\to\infty$ gives
\begin{align*}
 \overline{\mathcal B}_{u,v}(x,y)
 ={}&\frac1{(Zq;q)_\infty(ZWq;q)_{2v}}
 \sum_{j=0}^{v}
 \frac{(Z^2W)^jq^{2j^2}}
 {(q^2;q^2)_j(Z^2Wq^2;q^2)_j}\times
 \frac1{(q^2;q^2)_{v-j}(Wq^2;q^2)_{v-j}}.
\end{align*}
The terminating $q$-Chu--Vandermonde summation
\cite[Eq.~(II.7)]{GasperRahman} with base $q^2$ reads
\begin{equation}\label{eq:q-Chu-explicit-vacuum}
	{}_2\phi_1\left[
	\begin{matrix}q^{-2m},B\\C\end{matrix};q^2,
	\frac{Cq^{2m}}{B}\right]
	=\frac{(C/B;q^2)_m}{(C;q^2)_m},
	\qquad m\in\Nzero.
\end{equation}
Substituting $m=v$, $B=W^{-1}q^{-2v}$, and $C=Z^2Wq^2$ in \eqref{eq:q-Chu-explicit-vacuum} gives
\begin{align*}
 &\quad\sum_{j=0}^{v}
 \frac{(Z^2W)^jq^{2j^2}}
 {(q^2;q^2)_j(Z^2Wq^2;q^2)_j
  (q^2;q^2)_{v-j}(Wq^2;q^2)_{v-j}}
 ={}\frac{(Z^2W^2q^{2v+2};q^2)_v}
 {(q^2;q^2)_v(Wq^2;q^2)_v} \frac1{(Z^2Wq^2;q^2)_v}.
\end{align*}
This proves \eqref{eq:Bbar-vacuum}.

For the second limit, put $\ell=L-v$.
The reciprocity formula \eqref{eq:Psi-reciprocity-core} rewrites
\eqref{eq:initial-alpha-general} as
\begin{align*}
 \alpha^{(0)}_{u,v}
 =Z^{-u}W^{-\ell}q^{\mathcal Q(u,-\ell)}
 \Psi_{u,\ell}(Z^{-1},W^{-1};q).
\end{align*}
Then
\begin{align}\label{eq:alpha-expanded-before-limit}
 &\frac{(q^2;q^2)_\infty}{\Gamma_{L}}\alpha^{(0)}_{u,v}
 =\frac{(q^2;q^2)_\infty x^{-u}y^{-v}
 q^{-u^2-2uv-2v^2}}
 {(x^{-1}q^{1-2u-2v};q)_u
  ((y/x)q^{2v+1};q)_{2\ell}}\notag\\
 &\quad\times
 \sum_{j=0}^{\min(\lfloor u/2\rfloor,\ell)}
 \frac{(y/x^2)^jq^{-2uj+2j^2}}
 {(q;q)_{u-2j}(q^2;q^2)_j}\frac{((y/x)q^{u+2v+1};q)_{2(\ell-j)}}
 {((y/x^2)q^{2-2u};q^2)_j
  (q^2;q^2)_{\ell-j}(yq^{2u+4v+2};q^2)_{\ell-j}}.
\end{align}
For each fixed $0\le j\le\lfloor u/2\rfloor$, we have the following limit as
$L=\ell+v\to\infty$
\begin{align*}
	\lim_{L\to \infty} \frac{(q^2;q^2)_\infty}{(q^2;q^2)_{\ell-j}}
	\frac{((y/x)q^{u+2v+1};q)_{2(\ell-j)}}      {((y/x)q^{2v+1};q)_{2\ell}(yq^{2u+4v+2};q^2)_{\ell-j}}
	=   \frac{1}{((y/x)q^{2v+1};q)_u     (yq^{2u+4v+2};q^2)_{\infty}} .
\end{align*}

Reversing the factors as in \eqref{eq:pochhammer-inversion-core} gives
\begin{equation*}
 (Cq^{-dM};q^d)_n
 =(-C)^nq^{-dMn+d\binom n2}
 (C^{-1}q^{d(M-n+1)};q^d)_n.
\end{equation*}
We apply this identity to $(x^{-1}q^{1-2u-2v};q)_u$ and
$((y/x^2)q^{2-2u};q^2)_j$ in \eqref{eq:alpha-expanded-before-limit}.
Letting $L\to\infty$ in \eqref{eq:alpha-expanded-before-limit} and collecting the factors independent of $j$ leaves the
finite sum
\begin{equation}\label{eq:alpha-terminal-sum}
 \sum_{j=0}^{\lfloor u/2\rfloor}
 \frac{(-1)^{u-j}q^{j(j-1)}}
 {(q;q)_{u-2j}(q^2;q^2)_j
  ((x^2/y)q^{2u-2j};q^2)_j}:=H_u(x^2/y).
\end{equation}
Set $t=x^2/y$ and write $u=2m+\varepsilon$ with
$\varepsilon\in\{0,1\}$. The finite sum becomes
\[
 H_u(t)=\frac{(-1)^u}{(q;q)_u}
 {}_2\phi_1\left[
 \begin{matrix}q^{-2m},q^{1-2\varepsilon-2m}\\
 t^{-1}q^{2-4m-2\varepsilon}
 \end{matrix};q^2,t^{-1}q\right]
 =\frac{(-1)^u}{(q;q)_u}
 \frac{(t^{-1}q^{1-2m};q^2)_m}
 {(t^{-1}q^{2-4m-2\varepsilon};q^2)_m},
\]
where the last equality again follows from \eqref{eq:q-Chu-explicit-vacuum}.
Reversing the two shifted factorials gives
\[
 H_u(t)=\frac{(-1)^uq^{\binom u2}}{(q;q)_u}
 \frac{(tq;q^2)_{\lfloor u/2\rfloor}}
 {(tq^{2\lceil u/2\rceil};q^2)_{\lfloor u/2\rfloor}}.
\]
Substituting the formula for $H_u(x^2/y)$ into the limit of
\eqref{eq:alpha-expanded-before-limit} gives
\eqref{eq:alphabar-vacuum}.
\end{proof}
For $t=1$, cancelling the common factors in $H_u(t)$ gives
\[
\frac{(q;q^2)_{\lfloor u/2\rfloor}}
{(q;q)_u(q^{2\lceil u/2\rceil};q^2)_{\lfloor u/2\rfloor}}
=\frac{1+q^u}{(1+\delta_{u,0})(q^2;q^2)_u},
\]
which proves \eqref{eq:H-one-intro}.

The next lemma justifies taking $x\to1$ in the finite coefficients
$\mathcal B_{N,S}(u,v;x,y;L)$.

\begin{lemma}\label{lem:x-one-specialization}
For $0\le u\le N$ and $0\le S\le v\le L$, the rational function
$\mathcal B_{N,S}(u,v;x,1;L)$ has a finite limit as $x\to1$.
\end{lemma}

\begin{proof}
Put $m=N-u$ and $n=v-S$. Setting
$z=xq^{2u+2v}$ and $w=q^{-2u-4v}$ in
\eqref{eq:Psi-definition-core} gives
\begin{align}\label{eq:Psi-before-x-one}
 &\Psi_{m,n}(xq^{2u+2v},q^{-2u-4v};q)\notag\\
 &\quad=\frac1{(xq^{2u+2v+1};q)_m
                  (xq^{1-2v};q)_{2n}}
 \sum_{j=0}^{\min(\lfloor m/2\rfloor,n)}
 \frac{x^{2j}q^{2uj+2j^2}}
 {(q;q)_{m-2j}(q^2;q^2)_j(x^2q^{2u+2};q^2)_j}\notag\\
 &\qquad\qquad\times
 \frac{(xq^{m-2v+1};q)_{2(n-j)}}
 {(q^2;q^2)_{n-j}(q^{-2u-4v+2};q^2)_{n-j}}.
\end{align}
The factor $(xq^{1-2v};q)_{2n}$ is an empty product when $n=0$.
If $S>0$ and $n>0$, its largest exponent is $-2S<0$, so the product
is nonzero at $x=1$. All other denominator factors are also nonzero there.

It remains to consider $S=0<v$, for which $n=v$ and
\[
 (xq^{1-2v};q)_{2v}
 =(1-x)(xq^{1-2v};q)_{2v-1}.
\]
Let $F(x)$ denote the sum over $j$ on the right-hand side of
\eqref{eq:Psi-before-x-one}, with $n=v$.
For $0\le m<2v$, the numerator factorial in the $j$-th summand of
$F(x)$ factors as
\[
 (xq^{m-2v+1};q)_{2(v-j)}
 =(xq^{m-2v+1};q)_{2v-m-1}(1-x)(xq;q)_{m-2j}.
\]
We can therefore cancel $1-x$ in every summand of
\eqref{eq:Psi-before-x-one}. All remaining factors are nonzero at $x=1$.

For $m\ge2v$, the sum defining $F(x)$ runs over $0\le j\le v$.
The identity
\[
 \frac{(q^{m-2v+1};q)_{2(v-j)}}{(q;q)_{m-2j}}
 =\frac1{(q;q)_{m-2v}}
\]
and \eqref{eq:q-Chu-explicit-vacuum} give
\begin{align*}
 F(1)
 &=\frac1{(q;q)_{m-2v}}
   \sum_{j=0}^{v}
   \frac{q^{2uj+2j^2}}
   {(q^2;q^2)_j(q^{2u+2};q^2)_j
    (q^2;q^2)_{v-j}(q^{-2u-4v+2};q^2)_{v-j}}\\
 &=\frac1{(q;q)_{m-2v}(q^2;q^2)_v
               (q^{-2u-4v+2};q^2)_v}
   {}_2\phi_1\left[
   \begin{matrix}q^{-2v},q^{2u+2v}\\q^{2u+2}\end{matrix};q^2,q^2
   \right]\\
 &=\frac{(q^{2-2v};q^2)_v}
 {(q;q)_{m-2v}(q^2;q^2)_v
  (q^{-2u-4v+2};q^2)_v(q^{2u+2};q^2)_v}=0.
\end{align*}
The last equality holds because $v\ge1$ and the last factor of
$(q^{2-2v};q^2)_v$ is $1-q^0$. Consequently,
\[
P(x):=(x^2q^{2u+2};q^2)_vF(x)
\]
is a polynomial in $x$ whose coefficients are rational functions of $q$.
Since $P(1)=0$, $P(x)/(1-x)$ is a polynomial in $x$, and
\eqref{eq:Psi-before-x-one} becomes
\[
\frac{P(x)/(1-x)}
{(xq^{2u+2v+1};q)_m(xq^{1-2v};q)_{2v-1}
	(x^2q^{2u+2};q^2)_v}.
\]
Every denominator factor in this expression is nonzero at $x=1$.
The limit $x\to 1$ therefore exists also when $m\ge2v$.
\end{proof}

%
%

\begin{proposition}\label{prop:3cases}
	The following specializations hold.

\text{(i)} At $(x,y)=(1,q)$,
\begin{align}
 \overline{\mathcal B}_{0,v}\overline\alpha_{0,v}
 &=\frac{q^{2v^2-v}(1-q^{4v+1})}
 {(q;q)_\infty(q;q^2)_\infty},\label{eq:terminal-one-q-zero}\\
 \overline{\mathcal B}_{1,v}\overline\alpha_{1,v}
 &=-\frac{q^{2v^2+v}(1-q^{4v+3})}
 {(q;q)_\infty(q;q^2)_\infty}.\label{eq:terminal-one-q-one}
\end{align}

\text{(ii)} At $(x,y)=(q,q^2)$, put
$(\xi,\eta)=(u+2v+1,u)$.  Then
\begin{align}\label{eq:vacuum-terminal}
 \overline{\mathcal B}_{u,v}\overline\alpha_{u,v}
 =\frac{(-1)^u q^{u(u-1)+2uv+2v^2-v}}
 {(q;q)_\infty(q^2;q^2)_\infty
  |\operatorname{Stab}_{W(B_2)}(\xi,\eta)|}
 \Delta_{B_2}(-q^{u+2v+1},-q^u).
\end{align}

\text{(iii)} At $(x,y)=(1,1)$, put $(\xi,\eta)=(u+v,v)$.  Then
\begin{align}\label{eq:one-one-terminal-product}
 &(q;q)_\infty(q^2;q^2)_\infty
 \overline{\mathcal B}_{u,v}\overline\alpha_{u,v}\notag\\
 &\qquad=\frac{2(-1)^u}
 {|\operatorname{Stab}_{W(B_2)}(\xi,\eta)|}
 q^{\mathcal Q(u,v)-u-v}(1+q^u)(1+q^{u+2v}).
\end{align}
\end{proposition}

\begin{proof}
For $(x,y)=(1,q)$, the identities
\[
(q^{-2v}; q^2)_v = (-1)^v q^{-v^2-v} (q^2; q^2)_v,\qquad(q^{-2u-4v+1}; q^2)_v = (-1)^v q^{-2uv-3v^2} (q^{2u+2v+1}; q^2)_v
\]
give, on substitution in \eqref{eq:Bbar-vacuum},
\[
 (q;q)_\infty\overline{\mathcal B}_{u,v}(1,q)
 =\frac{q^{4v^2+2uv}(q;q)_{2u+2v}}
 {(q;q)_{2v}(q^{2u+1};q^2)_{2v}}.
\]
For $u\ge2$, the factor $(1;q^2)_{\lfloor u/2\rfloor}$ in
\eqref{eq:alphabar-vacuum} vanishes, so
$\overline\alpha_{u,v}(1,q)=0$. For $u=0,1$,
\eqref{eq:alphabar-vacuum} gives
\begin{align*}
 (q;q^2)_\infty\overline\alpha_{0,v}(1,q)
 &=q^{-2v^2-v}(q;q^2)_{2v+1},\\
 (q;q^2)_\infty\overline\alpha_{1,v}(1,q)
 &=-\frac{q^{-2v^2-v}(q;q^2)_{2v+2}}
 {(1-q)(1-q^{2v+1})(1-q^{2v+2})}.
\end{align*}
Multiplying these expressions by the corresponding values of
$\overline{\mathcal B}_{u,v}(1,q)$ gives \eqref{eq:terminal-one-q-zero}
and \eqref{eq:terminal-one-q-one}.

At $(x,y)=(q,q^2)$,
\eqref{eq:Bbar-vacuum} and \eqref{eq:alphabar-vacuum} reduce to
\begin{align*}
 (q;q)_\infty\overline{\mathcal B}_{u,v}(q,q^2)
 &=\frac{q^{4v^2+2uv+v}(q;q)_{2u+2v+1}(q^2;q^2)_u}
 {(q;q)_{2v}(q^2;q^2)_{u+2v}},\\
 (q^2;q^2)_\infty\overline\alpha_{u,v}(q,q^2)
 &=\frac{(-1)^uq^{u(u-1)-2v^2-2v}(1+q^u)}{1+\delta_{u,0}}\,
 \frac{(q^2;q^2)_{u+2v+1}(q;q)_{2v+1}}
 {(q^2;q^2)_u(q;q)_{2u+2v}(1-q^{u+2v+1})}.
\end{align*}
The product
$(q;q)_\infty(q^2;q^2)_\infty
\overline{\mathcal B}_{u,v}(q,q^2)\overline\alpha_{u,v}(q,q^2)$ is
\[
 \frac{(-1)^uq^{u(u-1)+2uv+2v^2-v}}{1+\delta_{u,0}}
 (1+q^u)(1+q^{u+2v+1})(1-q^{2v+1})(1-q^{2u+2v+1}).
\]
The denominator identity \eqref{eq:Delta-B2-definition} and
the stabilizer order $1+\delta_{u,0}$ of $(u+2v+1,u)$
give \eqref{eq:vacuum-terminal}.

At $(x,y)=(1,1)$, first set $y=1$ in
\eqref{eq:Bbar-vacuum} and then let $x\to1$ by Lemma~\ref{lem:x-one-specialization}. When $v>0$, cancelling the zero-exponent factors using
$1-x^2=(1-x)(1+x)$ gives
\begin{align*}
 \lim_{x\to1}\frac{(x^2q^{2-2v};q^2)_v}{(xq^{1-2v};q)_{2v}}
 &=\frac{2\prod_{j=1}^{v-1}(1-q^{-2j})}
 {\prod_{j=1}^{2v-1}(1-q^{-j})}=\frac{2(-1)^vq^{v^2}(q^2;q^2)_{v-1}}{(q;q)_{2v-1}}.
\end{align*}
Equation~\eqref{eq:Bbar-vacuum} now gives, for $v>0$,
\[
 (q;q)_\infty\overline{\mathcal B}_{u,v}(1,1)
 =\frac{2q^{4v^2+2uv-v}(q;q)_{2u+2v-1}(q^2;q^2)_u}
 {(q;q)_{2v}(q^2;q^2)_{u+2v-1}}.
\]
For $u>0$, \eqref{eq:alphabar-vacuum} shows
\[
 (q^2;q^2)_\infty\overline\alpha_{u,v}(1,1)
 =\frac{(-1)^uq^{u(u-1)-2v^2}(1+q^u)
       (q^2;q^2)_{u+2v}(q;q)_{2v}}
 {(q^2;q^2)_u(q;q)_{2u+2v-1}(1-q^{u+2v})}.
\]
For $u,v>0$, the product
$(q;q)_\infty(q^2;q^2)_\infty
\overline{\mathcal B}_{u,v}(1,1)\overline\alpha_{u,v}(1,1)$ is
\[
 2(-1)^uq^{\mathcal Q(u,v)-u-v}(1+q^u)(1+q^{u+2v}).
\]

The boundary values of $\overline\alpha_{0,v}(1,1)$ and
$\overline{\mathcal B}_{u,0}(1,1)$ are
\[
 (q^2;q^2)_\infty\overline\alpha_{0,v}(1,1)
 =q^{-2v^2}(q^2;q^2)_{2v},\qquad
 (q;q)_\infty\overline{\mathcal B}_{u,0}(1,1)=(q;q)_{2u}.
\]
When either index is zero, the product
$(q;q)_\infty(q^2;q^2)_\infty
\overline{\mathcal B}_{u,v}(1,1)\overline\alpha_{u,v}(1,1)$ equals
\[
 \begin{cases}
 2q^{2v^2-v}(1+q^{2v}),&u=0<v,\\
 (-1)^uq^{u(u-1)}(1+q^u)^2,&v=0<u,\\
 1,&u=v=0.
 \end{cases}
\]
The stabilizer of $(u+v,v)$ has order $1$ for $u,v>0$, order $2$
if exactly one of $u,v$ is zero, and order $8$ at the origin.
With these stabilizer orders, \eqref{eq:one-one-terminal-product}
agrees with the computed values for $u=0$ or $v=0$, completing the proof.
\end{proof}

\section{\texorpdfstring{Proofs of Theorems \ref{thm:intro-general-product} and \ref{thm:four-products}}{Proofs of the main theorems}}\label{sec:product-evaluations}
 We take limits coefficientwise in $q$, with $N\to\infty$
before $L\to\infty$. Extracting the lowest powers of $q$ in
\eqref{eq:Psi-definition-core} and \eqref{eq:alpha-expanded-before-limit}
gives lower bounds for the degrees of the normalized summands, uniformly in $N,L$. Fix a degree $d$. In \eqref{eq:finite-vacuum}, the double
sum contributes to $[q^d]$ through finitely many pairs $(u,v)$,
and the $2k$-fold sum through finitely many tuples
$(r_1,\ldots,r_k,s_1,\ldots,s_k)$.

For fixed $R,U$, the terminal sum \eqref{eq:Etilde-normalized-specialized}
has only finitely many contributing values of $t$ by the degree estimates and \eqref{eq:g-degree-bound}. The index $p$ ranges from
$0$ to $R$. Substituting this terminal sum into
\eqref{eq:general-finite-path-sum} sets $R=r_k$ and $U=s_k$.
The resulting degree bound grows quadratically with the indices $r_i,s_i$ and $t$. Hence only finitely many tuples
$(r_1,\ldots,r_k,s_1,\ldots,s_k,p,t)$ can contribute.
These finite sets are independent of $N,L$, so the limits may be
taken term by term.

\begin{proof}[Proof of Theorem~\ref{thm:intro-general-product} and of \eqref{eq:product-II}]
At \((x,y)=(q,q^2)\), the parameters are
\(Z_{p,t}=q^{2p+2t+1}\), \(W_{p,t}=q^{-2p-4t-2}\),
\(d_{p,t}(q,q^2)=q^{\mathcal Q(p,t)+p+2t}\), and
\(\Gamma_L=q^{2L^2+2L}\).  The finite expansion
\eqref{eq:Etilde-explicit} gives
\begin{align}
 &\frac{(q^2;q^2)_\infty}{\Gamma_L}
 \widetilde E^{a,b}_{R,U}(L;q,q^2;q)\notag\\
 &\quad=\sum_{p=0}^{R}\sum_{t=U}^{L}
 \Psi_{R-p,t-U}(Z_{p,t},W_{p,t};q)
 q^{\mathcal Q(p,t)+p+2t}g^{a,b}_{p,t}
 \frac{(q^2;q^2)_\infty}{\Gamma_L}\alpha^{(0)}_{p,t}.
 \label{eq:Etilde-normalized-specialized}
\end{align}
At this specialization $x^2/y=1$. By \eqref{eq:alphabar-vacuum}
and \eqref{eq:H-one-intro}, the limit of the normalized unit coefficient
in \eqref{eq:Etilde-normalized-specialized} is
\[
 \frac{q^{\binom p2-2t^2-2t}H_p(1)}
 {(q^{p+2t+1};q)_p(q^{2t+2};q)_p(q^{2p+4t+4};q^2)_\infty}.
\]
Comparing the resulting sum with \eqref{eq:tau-terminal-intro} gives
\begin{equation}\label{eq:tau-normalized-limit-intro}
 \tau^{a,b}_{R,U}(q)
 =\lim_{L\to\infty}\frac{(q^2;q^2)_\infty}{\Gamma_L}
 \widetilde E^{a,b}_{R,U}(L;q,q^2;q).
\end{equation}

In \eqref{eq:general-finite-path-sum}, first take \(N\to\infty\) and then
\(L\to\infty\). Using \eqref{eq:tau-normalized-limit-intro}, we obtain
\begin{align*}
 &\lim_{L\to\infty}\lim_{N\to\infty}
 \frac{(q;q)_\infty(q^2;q^2)_\infty}{\Gamma_L}
 S^{a,b}_{N,L}(q,q^2)\\
 &\quad=
 \sum_{\substack{r_1\ge\cdots\ge r_k\ge0\\
                  0\le s_1\le\cdots\le s_k}}
 \frac{q^{\sum_{i=1}^{k}
  (\mathcal Q(r_i,s_i)+r_i+2s_i)}
  \tau^{a,b}_{r_k,s_k}(q)}
 {\displaystyle
  \prod_{i=1}^{k-1}(q;q)_{r_i-r_{i+1}}
  \prod_{i=1}^{k}(q^2;q^2)_{s_i-s_{i-1}}}.
\end{align*}
Applying Lemma~\ref{lem:pointwise-vacuum} to
\eqref{eq:general-finite-expansion} gives
\begin{equation}\label{eq:general-infinite-weighted-side}
 \lim_{L\to\infty}\lim_{N\to\infty}
 \frac{(q;q)_\infty(q^2;q^2)_\infty}{\Gamma_L}
 S^{a,b}_{N,L}(q,q^2)
 =\sum_{p,t\ge0}\overline{\mathcal B}_{p,t}(q,q^2)
 d_{p,t}(q,q^2)^{h-1}g^{a,b}_{p,t}\overline\alpha_{p,t}(q,q^2).
\end{equation}

Now use the coordinates $(\xi,\eta)=(p+2t+1,p)$ from \eqref{eq:g-intro}.
In these variables,
\[
 d_{p,t}(q,q^2)=q^{(\xi^2+\eta^2-1)/2}.
\]
Proposition~\ref{prop:3cases}(ii) and \eqref{eq:g-intro} put the
summand of \eqref{eq:general-infinite-weighted-side} in the form
\[
 \frac{\widehat A_{a,b;h}(\xi,\eta)
       \Delta_{a,b}(\xi,\eta)}
 {(q;q)_\infty(q^2;q^2)_\infty
  |\operatorname{Stab}_{W(B_2)}(\xi,\eta)|}.
\]
The variables $p,t\ge0$ parametrize the representatives
$\xi>\eta\ge0$ with $\xi-\eta$ odd. The inverse is given by
$p=\eta$ and $t=(\xi-\eta-1)/2$. The stabilizer has order two when
$\eta=0$ and order one when $\eta>0$. Thus
Theorem~\ref{thm:general-chamber} evaluates
\eqref{eq:general-infinite-weighted-side} as the product in
\eqref{eq:general-product-direct}. This proves Theorem~\ref{thm:intro-general-product}.

For \((a,b)=(1,2)\), we have \(g^{1,2}_{p,t}=1\), so
\[
 E^{1,2}_{R,U}(L;x,y;q)=\delta_{R,0}\delta_{U,L},
 \qquad
 \widetilde E^{1,2}_{R,U}(L;x,y;q)
 =\frac{\Gamma_L}{(q;q)_R(q^2;q^2)_{L-U}}.
\]
Taking the limit in \eqref{eq:tau-normalized-limit-intro}
gives \(\tau^{1,2}_{R,U}(q)=1/(q;q)_R\). Hence the case \((a,b)=(1,2)\)
of Theorem~\ref{thm:intro-general-product} is \eqref{eq:product-II}.
\end{proof}

\begin{proof}[Proof of \eqref{eq:product-I} and \eqref{eq:product-III}]
Substituting \eqref{eq:reference-beta-general} into the Bailey step
\eqref{eq:Kplus-two-sums} gives
\begin{equation}\label{eq:finite-unit-coefficient}
	\beta^{(1)}_{R,U}
	=\frac{\Gamma_L}{(q;q)_R(q^2;q^2)_{L-U}}.
\end{equation}
After $k$ further Bailey steps, the chain formula \eqref{eq:iterated-Bailey-path} and the coefficient formula \eqref{eq:iterated-Bailey-coefficients} give
\begin{align}\label{eq:finite-vacuum}
 &\Gamma_L
 \sum_{\substack{N\ge r_1\ge\cdots\ge r_k\ge0\\
 0\le s_1\le\cdots\le s_k\le L}}
 \frac{\prod_{i=1}^{k}x^{r_i}y^{s_i}q^{\mathcal Q(r_i,s_i)}}
 {(q;q)_{N-r_1}
  \prod_{i=1}^{k-1}(q;q)_{r_i-r_{i+1}}(q;q)_{r_k}}\notag\\[-1mm]
 &\qquad\times
 \frac1{(q^2;q^2)_{s_1}
  \prod_{i=1}^{k-1}(q^2;q^2)_{s_{i+1}-s_i}
  (q^2;q^2)_{L-s_k}}\notag\\
 &=\sum_{u=0}^{N}\sum_{v=0}^{L}
 \mathcal B_{N,0}(u,v;x,y;L)
 (d_{u,v}(x,y))^{k+1}\alpha^{(0)}_{u,v}.
\end{align}

At each specialization, multiply \eqref{eq:finite-vacuum}
by \((q;q)_\infty(q^2;q^2)_\infty/\Gamma_L\). Take \(N\to\infty\) first, then
\(L\to\infty\). The left side gives
\begin{equation}\label{eq:Fplus-vacuum}
	F_k(x,y;q):=
	\sum_{\substack{r_1\ge\cdots\ge r_k\ge0\\
			0\le s_1\le\cdots\le s_k}}
	\prod_{i=1}^{k}
	\frac{x^{r_i}y^{s_i}q^{\mathcal Q(r_i,s_i)}}
	{(q;q)_{r_i-r_{i+1}}(q^2;q^2)_{s_i-s_{i-1}}}.
\end{equation}
 Lemma~\ref{lem:pointwise-vacuum} gives the corresponding limits on the
right-hand side of \eqref{eq:finite-vacuum}. Hence
\begin{equation}\label{eq:infinite-vacuum-sum}
 F_k(x,y;q)=\sum_{u,v\ge0}\overline{\mathcal B}_{u,v}(x,y)
 (d_{u,v}(x,y))^{k+1}\overline\alpha_{u,v}(x,y).
\end{equation}

When \((x,y)=(1,q)\), the factor \((1;q^2)_{\lfloor u/2\rfloor}\) in
\eqref{eq:alphabar-vacuum} leaves only \(u=0,1\). Then
\[
 d_{0,v}(1,q)=q^{2v^2+v},\qquad
 d_{1,v}(1,q)=q^{2v^2+3v+1}.
\]
Applying Proposition~\ref{prop:3cases}(i) to
\eqref{eq:infinite-vacuum-sum} gives
\begin{align*}
 &(q;q)_\infty(q;q^2)_\infty F_k(1,q;q)\\
 &\qquad=\sum_{v\ge0}\Bigl(
 q^{2hv^2+(h-2)v}-q^{2hv^2+(h+2)v+1}-q^{2hv^2+(3h-2)v+h-1}
 +q^{2hv^2+(3h+2)v+h+2}\Bigr).
\end{align*}
These four terms correspond, in order, to
\(r=-2v,2v+1,-2v-1,2v+2\) in
\[
 \sum_{r\in\mathbb Z}(-1)^rq^{h\binom r2+r}.
\]
Jacobi's triple product gives \(j(q;q^h)\), proving
\eqref{eq:product-I}.

For \((x,y)=(1,1)\), use \(\xi=u+v\) and \(\eta=v\). Then
\(\xi\ge\eta\ge0\), \(\mathcal Q(u,v)=\xi^2+\eta^2\), and
\((-1)^u=(-1)^{\xi+\eta}\). Multiply
\eqref{eq:infinite-vacuum-sum} by \((q;q)_\infty(q^2;q^2)_\infty\)
and apply Proposition~\ref{prop:3cases}(iii). The resulting summand is
\[
 \frac{2(-1)^{\xi+\eta}}
 {|\operatorname{Stab}_{W(B_2)}(\xi,\eta)|}
 q^{h(\xi^2+\eta^2)-\xi}
 (1+q^{\xi-\eta})(1+q^{\xi+\eta}).
\]
On $\mathbb Z^2$, the stabilizer orders are
\begin{equation}\label{eq:stabilizer-orders}
	|\operatorname{Stab}_{W(B_2)}(\xi,\eta)|
=\begin{cases}
	1,&\xi\eta\ne0,\quad \xi^2\ne\eta^2,\\
	2,&\xi\eta=0,\quad (\xi,\eta)\ne(0,0),\\
	2,&\xi^2=\eta^2>0,\\
	8,&\xi=\eta=0.
\end{cases}
\end{equation}
Then
\begin{align*}
	&\sum_{\xi\ge\eta\ge0}
	\frac{2(-1)^{\xi+\eta}q^{h(\xi^2+\eta^2)-\xi}}
	{|\operatorname{Stab}_{W(B_2)}(\xi,\eta)|}
	(1+q^{\xi-\eta})(1+q^{\xi+\eta})\notag\\
	 &\quad=2\sum_{\xi>\eta>0}(-1)^{\xi+\eta}q^{h(\xi^2+\eta^2)}
	(q^{-\xi}+q^\xi+q^{-\eta}+q^\eta)\notag\\
	&\qquad+\sum_{\xi>0}(-1)^\xi q^{h\xi^2}(q^{-\xi}+q^\xi+2)
	+2\sum_{\xi>0}q^{2h\xi^2}(q^{-\xi}+q^\xi)+1\notag\\
	&\quad=\sum_{\xi,\eta\in\mathbb Z}
	(-1)^{\xi+\eta}q^{h(\xi^2+\eta^2)-\xi}.
\end{align*}
We combine this bilateral expansion with \eqref{eq:infinite-vacuum-sum} and use
Jacobi's triple product evaluations
\[
 \sum_{m\in\mathbb Z}(-1)^mq^{hm^2-m}
 =j(q^{h-1};q^{2h}),\qquad
 \sum_{n\in\mathbb Z}(-1)^nq^{hn^2}
 =j(q^h;q^{2h}).
\]
This proves \eqref{eq:product-III}.
\end{proof}

Let $\operatorname{wt}(\mathbf r,\mathbf s)$ denote the summand in
\eqref{eq:Fplus-vacuum} at $(x,y)=(1,1)$, and let $\mathcal O_k(q)$
denote the sum on the left-hand side of \eqref{eq:product-IV}:
\begin{equation}\label{eq:O-intro-definition}
	\mathcal O_k(q):=
	\sum_{\mathbf r,\mathbf s}
	\Omega_{\mathbf r}^{\mathbf s}(q)
	\prod_{i=1}^k
	\frac{q^{\mathcal Q(r_i,s_i)}}
	{(q;q)_{r_i-r_{i+1}}(q^2;q^2)_{s_i-s_{i-1}}}.
\end{equation}
Here \(\sum_{\mathbf r,\mathbf s}\) runs over
\(r_1\ge\cdots\ge r_k\ge0\) and \(0\le s_1\le\cdots\le s_k\).

\begin{lemma}\label{lem:Omega-summation-by-parts}
For every integer \(k\ge1\), the following identity holds
coefficientwise in \(q\).
\[
 \sum_{\mathbf r,\mathbf s}\operatorname{wt}(\mathbf r,\mathbf s)
 \Omega_{\mathbf r}^{\mathbf s}(q)
 =\sum_{\mathbf r,\mathbf s}\operatorname{wt}(\mathbf r,\mathbf s)
 \bigl(q^{-r_1}-1\bigr).
\]
\end{lemma}

\begin{proof}
For fixed $\mathbf s$, put $d_i=r_i-r_{i+1}$, so that $d_k=r_k$.
Regrouping the terms in \eqref{eq:Omega-intro-definition} gives
\[
\Omega_{\mathbf r}^{\mathbf s}(q)
=q^{r_1+2s_1}
+\sum_{i=2}^kq^{r_i+2s_i}(1-q^{d_{i-1}}).
\]
For fixed $1\le i\le k$, write $\mathbf R=\mathbf r+\mathbf e_i$,
where $\mathbf e_i$ is the standard basis vector indexed by
$i$.  Put $D_j=R_j-R_{j+1}$, with $R_{k+1}=0$.
For $i>1$, the factor $1-q^{d_{i-1}}$ restricts the summation to
$d_{i-1}>0$. Then
$\mathbf r\mapsto\mathbf R$ is a bijection onto the chains satisfying $D_i>0$. Its inverse is $\mathbf r=\mathbf R-\mathbf e_i$.
The quadratic exponent changes by
\[
\mathcal Q(R_i,s_i)-\mathcal Q(R_i-1,s_i)
=2R_i+2s_i-1.
\]
For $i=1$, only $d_1=D_1-1$ changes in the denominator.  For $i>1$,
the two changed differences are $d_{i-1}=D_{i-1}+1$ and
$d_i=D_i-1$.  Consequently,
\[
\frac{\operatorname{wt}(\mathbf r,\mathbf s)}
{\operatorname{wt}(\mathbf R,\mathbf s)}
=q^{-2R_i-2s_i+1}(1-q^{D_i})
\begin{cases}
	1,&i=1,\\
	(1-q^{D_{i-1}+1})^{-1},&i>1.
\end{cases}
\]
 Multiplying the ratio by
$\operatorname{wt}(\mathbf R,\mathbf s)q^{r_i+2s_i}$ and, for $i>1$,
by $1-q^{d_{i-1}}$, we obtain the $i$th reindexed summand. Since $r_i=R_i-1$ and
$d_{i-1}=D_{i-1}+1$ for $i>1$, this summand simplifies to
$\operatorname{wt}(\mathbf R,\mathbf s)q^{-R_i}(1-q^{D_i})$.
This term vanishes when $D_i=0$.
Summing after the change of variables gives
\[
 \sum_{\mathbf r}\operatorname{wt}(\mathbf r,\mathbf s)q^{r_i+2s_i}
 \begin{cases}1,&i=1,\\1-q^{d_{i-1}},&i>1\end{cases}
 =\sum_{\mathbf r}\operatorname{wt}(\mathbf r,\mathbf s)
   q^{-r_i}(1-q^{d_i}).
\]
The sum over $i$ now telescopes
\[
\sum_{\mathbf r}\operatorname{wt}(\mathbf r,\mathbf s)
\Omega_{\mathbf r}^{\mathbf s}(q)
=\sum_{\mathbf r}\operatorname{wt}(\mathbf r,\mathbf s)
\sum_{i=1}^k
(q^{-r_i}-q^{-r_{i+1}})
=\sum_{\mathbf r}\operatorname{wt}(\mathbf r,\mathbf s)
(q^{-r_1}-1).
\]
Summing over $\mathbf s$ now completes the proof.
\end{proof}

Put
\begin{equation}\label{def:Bcircle}
	\mathcal B^\circ_{N,S}(u,v)
	:=\lim_{x\to1}\mathcal B_{N,S}(u,v;x,1;L)
	=\lim_{x\to1}\Psi_{N-u,v-S}
	(xq^{2u+2v},q^{-2u-4v};q),
\end{equation}
and use $\mathcal B_{N,S}(u,v;1,1;L)$ for the same value.
Define
\[
 \omega_{u,v}:=\frac{q^{u+2v}+q^u+q^{-u}+q^{-u-2v}-2}{2}.
\]
 In Lemma~\ref{lem:kernel-contiguous}, take $\rho=xq^u$,
$\sigma=q^{u+2v}$, $m=N-u$, and $n=v-S$. Then letting $x\to1$ as in
Lemma~\ref{lem:x-one-specialization} and dividing the first
relation by two gives
\begin{align}
 \omega_{u,v}\mathcal B^\circ_{N,S}(u,v)
 ={}&\omega_{N,S}\mathcal B^\circ_{N,S}(u,v)
 -\frac{q^{-N}+q^{-N-2S}}2\mathcal B^\circ_{N-1,S}(u,v)\notag\\
 &-\frac{q^{N+2S}}2\mathcal B^\circ_{N,S+1}(u,v).
 \label{eq:scalar-first-covariance}
\end{align}

\begin{proof}[Proof of \eqref{eq:product-IV}]
At \((x,y)=(1,1)\), Lemma~\ref{lem:intertwining-core} reduces to
\begin{align*}
 &\sum_{r=u}^{N}\sum_{s=S}^{v}
 \frac{q^{\mathcal Q(r,s)}}
 {(q;q)_{N-r}(q^2;q^2)_{s-S}}
 \mathcal B^\circ_{r,s}(u,v)=q^{\mathcal Q(u,v)}\mathcal B^\circ_{N,S}(u,v).
\end{align*}
Fix \(L\ge1\) and specialize the unit pair given by \eqref{eq:initial-alpha-general} and \eqref{eq:reference-beta-general} at \((x,y)=(1,1)\), so \(\Gamma_L=q^{2L^2}\).
Then
\[
 \delta_{N,0}\delta_{S,L}
 =\sum_{u=0}^{N}\sum_{v=S}^{L}
 \mathcal B^\circ_{N,S}(u,v)\alpha^{(0)}_{u,v}.
\]
After \(k+1\) Bailey steps, the second sequence is
\begin{equation}\label{eq:Omega-finite-alpha}
 \beta_{N,S}:=\sum_{u=0}^N\sum_{v=S}^L
 \mathcal B^\circ_{N,S}(u,v)
 q^{(k+1)\mathcal Q(u,v)}\alpha^{(0)}_{u,v}.
\end{equation}

Multiply \eqref{eq:scalar-first-covariance}, with $S=0$, by
$q^{(k+1)\mathcal Q(u,v)}\alpha^{(0)}_{u,v}$ and sum over
$0\le u\le N$, $0\le v\le L$. Using
$\omega_{N,0}=q^N+q^{-N}-1$ gives
\begin{align}\label{eq:Omega-finite-transfer}
 q^{-N}(\beta_{N,0}-\beta_{N-1,0})-\beta_{N,0}
 ={}&\sum_{u=0}^N\sum_{v=0}^L
 \omega_{u,v}\mathcal B^\circ_{N,0}(u,v)
 q^{(k+1)\mathcal Q(u,v)}\alpha^{(0)}_{u,v}\notag\\
 &+q^N\Big(\frac12\beta_{N,1}-\beta_{N,0}\Big),
\end{align}
where we set $\beta_{-1,0}=0$.  By
\eqref{eq:finite-unit-coefficient} and \eqref{eq:iterated-Bailey-path},
the normalized $\beta_{N,S}$ has no negative powers of $q$ for
$S=0,1$. Hence  
\[
\lim_{N\to\infty}q^N
\frac{(q;q)_\infty(q^2;q^2)_\infty}{q^{2L^2}}
\left(\frac12\beta_{N,1}-\beta_{N,0}\right)=0.
\]

To simplify the left-hand side of \eqref{eq:Omega-finite-transfer}, we use the elementary identity
\[
q^{-N}\left\{
\frac1{(q;q)_{N-r_1}}-\frac1{(q;q)_{N-1-r_1}}
\right\}-\frac1{(q;q)_{N-r_1}}
=\frac{q^{-r_1}-1}{(q;q)_{N-r_1}}.
\]
Applying this identity to \eqref{eq:finite-vacuum} at $(x,y)=(1,1)$ gives
\begin{align*}
 &\quad\lim_{L\to\infty}\lim_{N\to\infty}
 \frac{(q;q)_\infty(q^2;q^2)_\infty}{q^{2L^2}}
 \bigl(q^{-N}(\beta_{N,0}-\beta_{N-1,0})-\beta_{N,0}\bigr)\\
 &=\lim_{L\to\infty}\lim_{N\to\infty}
 \sum_{\substack{N\ge r_1\ge\cdots\ge r_k\ge0\\
                   0\le s_1\le\cdots\le s_k\le L}}
 \operatorname{wt}(\mathbf r,\mathbf s)(q^{-r_1}-1)
 \frac{(q;q)_\infty}{(q;q)_{N-r_1}}
 \frac{(q^2;q^2)_\infty}{(q^2;q^2)_{L-s_k}}\\
 &=\sum_{\mathbf r,\mathbf s}
 \operatorname{wt}(\mathbf r,\mathbf s)(q^{-r_1}-1)
 =\mathcal O_k(q).
\end{align*}
The final equality follows from Lemma~\ref{lem:Omega-summation-by-parts}.

We now normalize \eqref{eq:Omega-finite-transfer} by $(q;q)_\infty(q^2;q^2)_\infty/q^{2L^2}$ and take the prescribed limits.
	On the right-hand side, Lemma~\ref{lem:pointwise-vacuum} gives
\begin{equation}\label{eq:Omega-alpha-limit}
	\mathcal O_k(q)
	=\sum_{u,v\ge0}\overline{\mathcal B}_{u,v}
	q^{(k+1)\mathcal Q(u,v)}\omega_{u,v}\overline\alpha_{u,v}.
\end{equation}
Put \(\xi=u+v\) and \(\eta=v\), as in the proof of
\eqref{eq:product-III}. Since \(q^u=q^{\xi-\eta}\) and
\(q^{u+2v}=q^{\xi+\eta}\), we have
\begin{align*}
&	2\omega_{u,v}
	=(q^\xi+q^{-\xi})(q^\eta+q^{-\eta})-2,\\
&	q^{-\xi}(1+q^{\xi-\eta})(1+q^{\xi+\eta})
	=q^\xi+q^{-\xi}+q^\eta+q^{-\eta}.
\end{align*}
Proposition~\ref{prop:3cases}(iii) and the stabilizer orders in
\eqref{eq:stabilizer-orders} therefore give
\begin{align*}
	&(q;q)_\infty(q^2;q^2)_\infty\mathcal O_k(q)\\
	&\quad=\sum_{\xi\ge\eta\ge0}
	\frac{2(-1)^{\xi+\eta}q^{h(\xi^2+\eta^2)-\xi}
		\omega_{\xi-\eta,\eta}}
	{|\operatorname{Stab}_{W(B_2)}(\xi,\eta)|}
	(1+q^{\xi-\eta})(1+q^{\xi+\eta})\\
	&\quad=\sum_{\xi>\eta>0}(-1)^{\xi+\eta}q^{h(\xi^2+\eta^2)}
		\left( (q^{2\xi}+q^{-2\xi})(q^\eta+q^{-\eta})
		 +(q^\xi+q^{-\xi})(q^{2\eta}+q^{-2\eta})\right)\\
		&\qquad +\sum_{\xi>0}(-1)^\xi q^{h\xi^2}
	(q^{2\xi}+q^{-2\xi}+q^\xi+q^{-\xi}) +\sum_{\xi>0}q^{2h\xi^2}
	(q^{3\xi}+q^{-3\xi}+q^\xi+q^{-\xi})+1\\
	&\quad=\bigg(\sum_{\xi\in\mathbb Z}(-1)^\xi q^{h\xi^2-2\xi}\bigg)
	\bigg(\sum_{\eta\in\mathbb Z}(-1)^\eta q^{h\eta^2-\eta}\bigg)\\
	&\quad=j(q^{h-2};q^{2h})j(q^{h-1};q^{2h}).
\end{align*}
This proves \eqref{eq:product-IV} and completes the proof of
Theorem~\ref{thm:four-products}.
\end{proof}

\section*{Declarations}

\noindent\textbf{Funding.}
This work was supported by the National Natural Science Foundation of China
(Grant No.~12071235) and the Fundamental Research Funds for the Central
Universities of China (Grant Nos.~63261129 and~63261210).

\par\noindent\textbf{Competing interests.}
The authors declare no competing interests.

\par\noindent\textbf{Data availability.}
No datasets were generated or analysed during this study.

\par\noindent\textbf{Use of AI.}
The authors used ChatGPT-5.6 Pro and ChatGPT-6 Pro (OpenAI) to assist with calculations, language editing and proofreading. The authors take full responsibility for the final manuscript.

\end{document}